\documentclass[11pt,a4paper]{article}

\usepackage[margin=25mm]{geometry}
\usepackage{amsmath,amssymb,amsthm,mathtools,mathrsfs}
\usepackage{enumitem}
\usepackage{microtype}
\usepackage{aliascnt}
\usepackage{xcolor}
\usepackage{hyperref}
\usepackage[nameinlink,noabbrev]{cleveref}
\usepackage{authblk}
\usepackage{tikz}

\newtheorem{theorem}{Theorem}[section]
\newaliascnt{proposition}{theorem}
\newtheorem{proposition}[proposition]{Proposition}
\aliascntresetthe{proposition}
\newaliascnt{lemma}{theorem}
\newtheorem{lemma}[lemma]{Lemma}
\aliascntresetthe{lemma}
\newaliascnt{corollary}{theorem}
\newtheorem{corollary}[corollary]{Corollary}
\aliascntresetthe{corollary}
\theoremstyle{definition}
\newaliascnt{definition}{theorem}
\newtheorem{definition}[definition]{Definition}
\aliascntresetthe{definition}
\newaliascnt{example}{theorem}
\newtheorem{example}[example]{Example}
\aliascntresetthe{example}
\theoremstyle{remark}
\newaliascnt{remark}{theorem}
\newtheorem{remark}[remark]{Remark}
\aliascntresetthe{remark}

\hypersetup{
  colorlinks=true,
  linkcolor=blue,
  citecolor=blue,
  urlcolor=blue,
  bookmarksnumbered=true,
  pdfdisplaydoctitle=true,
  pdftitle={Atlas selectors and residual memory for exact ReLU realization of lattice refinement iterates},
  pdfauthor={Tsogtgerel Gantumur and Boldsaikhan Bolorkhuu},
  pdfsubject={Exact ReLU realization of stationary and nonautonomous lattice refinement iterates},
  pdfkeywords={ReLU networks; refinement operators; lattice endomorphisms; atlas selectors; residual memory; cascade algorithms; continuous piecewise linear functions}
}

\newcommand{\R}{\mathbb R}
\newcommand{\Z}{\mathbb Z}
\newcommand{\T}{\mathbb T}
\newcommand{\supp}{\operatorname{supp}}
\newcommand{\ReLU}{\operatorname{ReLU}}
\newcommand{\Rep}{\operatorname{Rep}}
\newcommand{\Ups}{\Upsilon}
\newcommand{\emb}{\iota}
\newcommand{\cE}{\mathcal E}
\newcommand{\cA}{\mathcal A}
\newcommand{\cF}{\mathcal F}
\newcommand{\cM}{\mathcal M}
\newcommand{\cP}{\mathcal P}
\newcommand{\cT}{\mathcal T}
\newcommand{\cR}{\mathcal R}
\newcommand{\rhoA}{\rho_A}
\newcommand{\TA}{\mathbb T_\Lambda}
\newcommand{\DA}{\mathfrak D_A}
\newcommand{\KA}{\mathfrak K_A}
\newcommand{\norm}[1]{\lVert #1\rVert}

\title{Atlas selectors and residual memory for exact ReLU realization\\of lattice refinement iterates}
\author[1,2]{Tsogtgerel Gantumur}
\author[2]{Boldsaikhan Bolorkhuu}
\affil[1]{McGill University}
\affil[2]{National University of Mongolia}
\date{December 2026}

\begin{document}
\maketitle

\begin{abstract}
We study refinement cascades on a full-rank lattice with an expansive lattice endomorphism. For compactly supported continuous piecewise linear data, we prove exact ReLU realization of stationary homogeneous and affine refinement iterates with fixed width, linear depth, and uniformly bounded weights and biases. The fixed-width, linear-depth result extends to stage-dependent matrix masks on a common finite support and forcing profiles of uniformly bounded realization complexity supported in a common compact set. More general estimates account for the realization complexity of the seed and individual forcing profiles. The construction uses an atlas of the residual torus, an exact selector for agreeing local updates, and an injective piecewise linear memory lift permitting backward evaluation. Backward replay recovers the residual orbit exactly even under sufficiently small perturbations of the terminal memory. We establish the sharp exponential order of the admissible perturbation size. An atlas of \(d+1\) charts suffices in dimension \(d\), and this is minimal among open covers admitting continuous local lifts.
\end{abstract}



\section{Introduction}
\label{sec:introduction}

Refinement operators provide a simple way of generating functions with structure on many spatial scales. For example, consider the scalar binary operator \(Vh(t)=h(2t)+h(2t-1)\) and the tent function \(g(t)=\max(0,1-|2t-1|)\). We have
\[
  V^ng(t)=\sum_{j=0}^{2^n-1}g(2^nt-j).
\]
The number of tents grows exponentially with \(n\). However, \(V^ng=g^{\circ(n+1)}\), so \(V^ng\) admits an exact ReLU realization of fixed width and depth \(O(n)\). 
Iterations of the tent map were used in the depth-separation results of \cite{telgarsky2016}. Daubechies et al.\ \cite{refinable} obtained the same orders of width and depth for general homogeneous scalar binary refinement with compactly supported continuous piecewise linear (CPwL) seeds in a preserved support window.

In \cite{loop} we extend the scalar binary realization result to homogeneous vector-valued \(M\)-ary refinement. In several parameter dimensions, the geometry of the refinement rule becomes more involved, particularly when the dilation couples the coordinates. General dilations and matrix masks are familiar from the classical theory of multivariate refinement and vector cascades, where the main questions concern convergence, regularity and refinable functions \cite{hanjia,han}. The tensor-product construction in \cite{tensor} treats homogeneous scalar dyadic refinement in two parameter dimensions.

The residual-memory construction of \cite{affine1d} gives linear-depth affine realization in one dimension using backward evaluation and offset frames, for general compactly supported CPwL forcing when \(M\ge3\) and seam-separated forcing when \(M=2\). The binary case with arbitrary compactly supported CPwL forcing is treated in \cite{folding} using reflection folding and cone switching. Li and Wang \cite{liwang} establish fixed-width, linear-depth realization for one-dimensional binary nonstationary matrix refinement with prescribed mask streams on a common finite support, and worst-case optimality of the depth order at fixed width in a scalar subclass.

In this paper, we study exact ReLU realizations of multivariate refinement cascades on full-rank lattices. More precisely, we consider refinement operators of the form
\[
  (W_rg)(t)=\sum_\lambda C_\lambda^{[r]}g(At-\lambda)+B_r(t),
  \qquad t\in\R^d,
\]
where \(\Lambda\subset\R^d\) is a full-rank lattice, \(A:\R^d\to\R^d\) is an expansive endomorphism with \(A\Lambda\subset\Lambda\), the sum is over a fixed finite subset of \(\Lambda\), and the coefficients \(C_\lambda^{[r]}\) are matrices.

Given a fixed CPwL seed \(f\) and CPwL forcing profiles \(B_r\), all supported in a common compact set, we prove that the iterates \(W_{n-1}\circ\cdots\circ W_0 f\) admit exact ReLU realizations of fixed width and depth \(O(n)\), provided the forcing profiles admit realizations of uniformly bounded width and depth. In the stationary homogeneous and affine cases, all weights and biases can also be bounded independently of \(n\).

More generally, we obtain estimates in terms of the realization complexity of the seed and individual forcing profiles. The width is bounded by a constant times the largest of the prescribed network widths, and the depth is at most the sum of their depths plus \(O(n)\). Outside copies of the prescribed networks, the weights and biases remain uniformly bounded when the mask matrices and the sup norms of the forcing profiles are uniformly bounded. The precise statement of the result is given in Section~\ref{ss:general-main-theorem}.

This result contains the finite-iterate realization results for compactly supported data in \cite{refinable,loop,affine1d,folding,liwang,frame1d} in one dimension and in \cite{tensor} for planar dyadic refinement. In the stationary homogeneous and affine cases, the uniform coefficient bound improves the exponential upper bounds established in \cite{loop,tensor,affine1d,folding}.

The linear depth order at fixed width is already optimal for the tent example above. Each hidden layer of width at most \(W\) subdivides any interval on which the preceding layer is affine into at most \(W+1\) intervals. Since \(V^ng\) has \(2^{n+1}\) affine pieces on \([0,1]\), any exact realization of width \(W\) and depth \(L\) must satisfy \((W+1)^L\ge 2^{n+1}\). For genuinely nonstationary binary masks, see also the lower bound in \cite{liwang}.

\begin{example}[Reducible and coupled dilations]
\label{ex:reducible-dilations}
The quincunx and shear dilations on \(\Z^2\) are given by
\begin{equation}
\label{eq:intro-shear}
  Q=\begin{pmatrix}1&1\\1&-1\end{pmatrix},
  \qquad A_{\rm sh}=\begin{pmatrix}2&1\\0&2\end{pmatrix}.
\end{equation}
Since \(Q^2=2I_2\), grouping two stationary scalar refinement steps reduces the quincunx problem to the planar dyadic case of \cite{tensor}. More generally, if \(A^k=aI_d\) for some positive integer \(k\) and scalar \(a\), blocking \(k\) steps gives a scalar dilation. For the shear \(A_{\rm sh}\), on the other hand, no positive power is diagonalizable, so blocking cannot reduce the residual dynamics to a coordinatewise one. We use this example throughout the paper.
Further examples involving different translation lattices and periodic motifs are given in Section~\ref{ss:lattice-examples}.
\end{example}

In the usual vectorization over a fundamental cell, a discontinuous digit map selects the matrix of the refinement step. For scalar binary refinement on \(\Z\), for example, the vector \(G_g(x)=(g(x+k))_{k\in\Z}\), \(0\le x<1\), satisfies
\[
  G_{Vg}(x)=T_{\lfloor2x\rfloor}G_g(2x-\lfloor2x\rfloor),
\]
where the two transition matrices are determined by the mask. In \cite{frame1d} the binary branch choices are handled by switching between agreeing local descriptions in two overlapping charts.

The discontinuity comes from the choice of representatives in a fundamental cell of the lattice. On the torus \(\TA=\R^d/\Lambda\), the map induced by \(A\) is continuous. We describe the refinement cascade using overlapping local lift charts of this torus, on each of which representatives can be chosen continuously. Compact physical support supplies a common finite storage window. The local updates from two valid source charts agree when expressed in the same valid target chart. We use this agreement to construct an exact ReLU selector. An atlas of \(d+1\) charts suffices in parameter dimension \(d\).

In the presence of forcing, the primal Horner recursion proceeds backward along the residual orbit. Following the one-dimensional construction in \cite{affine1d}, we augment the polyhedral torus controller with a memory coordinate separating distinct predecessors. The resulting map is injective with a CPwL inverse on its image, permitting exact backward replay. Normalizing the recursion and restoring the final magnitude by successive scalar multiplications give the coefficient bound.

The inverse memory map can be constructed so that small perturbations of the memory coordinate leave the recovered residual unchanged. For an orbit of length \(n\), we establish matching exponential bounds on the size of terminal memory perturbations under which the entire residual orbit can be recovered exactly.

Section~\ref{sec:intrinsic-cascade} develops the intrinsic cascade, and Sections~\ref{sec:torus-controller} and~\ref{sec:finite-atlas} construct the atlas and its finite transport. The memory lift and the proof of the realization theorem are in Sections~\ref{sec:memory} and~\ref{sec:horner-main}, respectively. Section~\ref{ss:varying-dilation} extends the construction to a finite family of dilations.

\section{Lattice refinement and the intrinsic cascade}
\label{sec:intrinsic-cascade}

\subsection{Network and CPwL conventions}
\label{ss:network-conventions}

We use fully connected ReLU networks with at least one hidden layer and an affine output layer. The width is the maximal hidden layer dimension, and the depth is the number of hidden layers. Write \(\Ups_{W,L}(\ReLU;d,N)\) for the functions realized by such networks with input dimension \(d\), output dimension \(N\), width at most \(W\), and depth at most \(L\).

We use CPwL for maps that are affine on the cells of a locally finite polyhedral subdivision and continuous across the cells. On a compact finite polyhedral complex the subdivision may be taken finite. We repeatedly use the following standard facts.

\begin{remark}[Fixed CPwL realization facts]
\label{rem:cpwl-facts}
Every fixed CPwL map on a compact finite polyhedral complex admits a global extension with finitely many affine pieces and an exact finite ReLU realization, with vector-valued maps realized componentwise \cite{relu-fem}.  For the extension, extend a compatible triangulation, after subdivision if necessary, to an ambient cube, assign values at the added vertices consistently with the original map, interpolate affinely, and precompose with the coordinate clamp to that cube.  We use such finite global extensions throughout.  A compactly supported CPwL map has a finite exact realization by taking the cube boundary outside its support.  Affine precomposition, finite direct sums, finite linear combinations, and composition with fixed CPwL maps have fixed architectural cost.  A fixed finite-dimensional state can be carried through a network using signed ReLU channels.  We retain separate signed-channel interfaces between modules so that adjoining affine maps need not be multiplied together.  Throughout the paper the networks are exact real-arithmetic objects.  Questions of finite precision and bit complexity lie outside the scope of the paper.
\end{remark}

For explicit state estimates we use the max norm \(\norm x_\infty=\max_j|x_j|\) and its induced matrix norm. For vector-valued maps we write \(\norm g_\infty=\sup_t\norm{g(t)}_\infty\). We choose a separate adapted norm for the support-window construction below.

\subsection{Lattice endomorphisms, inverse branches, and the shear}
\label{ss:lattice-endomorphism}

Let \(\Lambda=L\Z^d\) be a full-rank lattice in \(\R^d\), with the columns of \(L\) forming a lattice basis. Let \(A\) be a linear map with \(A\Lambda\subset\Lambda\), and assume that \(A\) is expansive, meaning that all its eigenvalues have modulus greater than one. We denote the residual torus by \(\TA=\R^d/\Lambda\), and write \([y]\) for the class of \(y\in\R^d\). A representative of a point of the torus will be called a lift. For the integer lattice we write \(\T^d=\R^d/\Z^d\), with \(\T=\R/\Z\). In lattice coordinates the dilation is represented by the integer matrix
\[
  M:=L^{-1}AL\in\Z^{d\times d}.
\]
The induced torus endomorphism \(\rhoA:\TA\to\TA\), \(\rhoA([y])=[Ay]\), is a finite covering of degree
\[
  m_A=[\Lambda:A\Lambda]=|\det A|.
\]
We distinguish the digit quotient \(\DA:=\Lambda/A\Lambda\) from the predecessor kernel
\[
  \KA:=A^{-1}\Lambda/\Lambda=\ker\rhoA.
\]
Multiplication by \(A\) gives a canonical isomorphism \(\KA\simeq\DA\). Given a lift \(\tilde y\) of \(y\in\TA\), the predecessors of \(y\) under \(\rhoA\) are the points \([A^{-1}(\tilde y+q)]\), where \(q\) runs through representatives of \(\DA\). The digit quotient thus labels the inverse branches wherever the lift \(\tilde y\) varies continuously. The kernel \(\KA\) describes the possible differences between predecessors and will enter the memory construction.

The intrinsic statements below are independent of the choice of lattice basis.

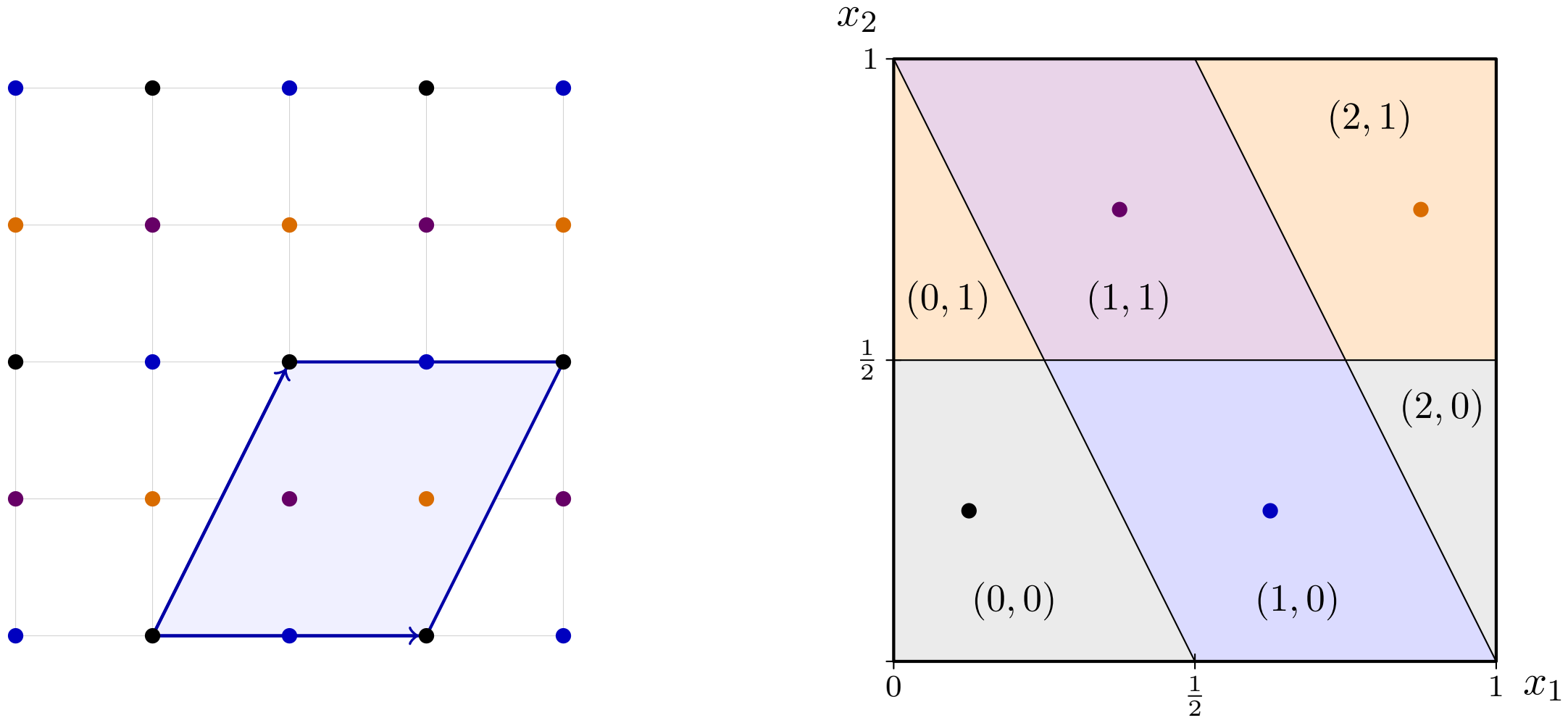
\begin{figure}[tb]
\centering
\begin{minipage}[b]{0.48\linewidth}\centering
\begin{tikzpicture}[x=1.25cm,y=1.25cm,line cap=round]
  \path[use as bounding box] (-2.25,-2.25) rectangle (2.25,2.25);
  \foreach \k in {-2,-1,0,1,2}{
    \draw[gray!35,very thin] (\k,-2)--(\k,2) (-2,\k)--(2,\k);
  }
  \filldraw[fill=blue!6,draw=blue!65!black,thick] (-1,-2)--(1,-2)--(2,0)--(0,0)--cycle;
  \draw[->,blue!65!black,thick,shorten >=2pt] (-1,-2)--(1,-2);
  \draw[->,blue!65!black,thick,shorten >=2pt] (-1,-2)--(0,0);
  \foreach \i in {-2,-1,0,1,2}{\foreach \j in {-2,-1,0,1,2}{
    \pgfmathtruncatemacro{\digitclass}{mod(2*\i+\j+12,4)}
    \ifcase\digitclass
      \fill[black] (\i,\j) circle[radius=2pt];
    \or
      \fill[orange!85!black] (\i,\j) circle[radius=2pt];
    \or
      \fill[blue!75!black] (\i,\j) circle[radius=2pt];
    \or
      \fill[violet!80!black] (\i,\j) circle[radius=2pt];
    \fi
  }}
\end{tikzpicture}\\[0.7cm]
{\small (a) Image sublattice and digit classes}
\end{minipage}\hfill
\begin{minipage}[b]{0.48\linewidth}\centering
\begin{tikzpicture}[x=5.5cm,y=5.5cm,line cap=round,line join=round]
  \fill[black!8]  (0,0) -- (0.5,0) -- (0.25,0.5) -- (0,0.5) -- cycle;
  \fill[blue!14] (0.5,0) -- (1,0) -- (0.75,0.5) -- (0.25,0.5) -- cycle;
  \fill[black!8]  (1,0) -- (1,0.5) -- (0.75,0.5) -- cycle;
  \fill[orange!20] (0,0.5) -- (0.25,0.5) -- (0,1) -- cycle;
  \fill[violet!17] (0.25,0.5) -- (0.75,0.5) -- (0.5,1) -- (0,1) -- cycle;
  \fill[orange!20] (0.75,0.5) -- (1,0.5) -- (1,1) -- (0.5,1) -- cycle;

  \draw[thick] (0,0) rectangle (1,1);
  \draw (0,0.5) -- (1,0.5);
  \draw (0,1) -- (0.5,0);
  \draw (0.5,1) -- (1,0);

  \node[font=\small] at (0.20,0.10) {$(0,0)$};
  \node[font=\small] at (0.67,0.10) {$(1,0)$};
  \node[font=\small] at (0.91,0.42) {$(2,0)$};
  \node[font=\small] at (0.09,0.60) {$(0,1)$};
  \node[font=\small] at (0.39,0.60) {$(1,1)$};
  \node[font=\small] at (0.79,0.90) {$(2,1)$};

  \fill[black] (0.125,0.25) circle[radius=2pt];
  \fill[blue!75!black] (0.625,0.25) circle[radius=2pt];
  \fill[violet!80!black] (0.375,0.75) circle[radius=2pt];
  \fill[orange!85!black] (0.875,0.75) circle[radius=2pt];

  \draw (0,-0.012) -- (0,0.012);
  \draw (0.5,-0.012) -- (0.5,0.012);
  \draw (1,-0.012) -- (1,0.012);
  \draw (-0.012,0) -- (0.012,0);
  \draw (-0.012,0.5) -- (0.012,0.5);
  \draw (-0.012,1) -- (0.012,1);
  \node[below,font=\scriptsize] at (0,0) {$0$};
  \node[below,font=\scriptsize] at (0.5,0) {$\tfrac12$};
  \node[below,font=\scriptsize] at (1,0) {$1$};
  \node[left,font=\scriptsize] at (0,0.5) {$\tfrac12$};
  \node[left,font=\scriptsize] at (0,1) {$1$};
  \node[below right] at (1.02,0) {$x_1$};
  \node[above left] at (0,1.02) {$x_2$};
\end{tikzpicture}\\[0.4em]
{\small (b) Inverse-branch polygons}
\end{minipage}
\caption{Two views of the shear dilation \(A_{\rm sh}\). (a) The image sublattice and its cosets. (b) The unit-square branch partition, with the four predecessors of \([(1/2,1/2)]\) marked. Colors correspond to digit classes.}
\label{fig:shear-ordinary-branches}
\end{figure}

\begin{example}[The shear quotients and branch geometry]
\label{ex:shear-quotients}
For \(\Lambda=\Z^2\) and \(A=A_{\rm sh}\) from \eqref{eq:intro-shear}, we have \(A_{\rm sh}^n=2^n\begin{pmatrix}1&n/2\\0&1\end{pmatrix}\) for \(n\ge1\), so no positive power is diagonalizable. The covering degree is four and \(\DA\simeq\Z/4\Z\): the class of \((0,1)\) generates the quotient, with twice that class equal to the class of \((-1,0)\). One may use \((0,0),(1,0),(0,1),(1,1)\) as representatives of \(\DA\). The classes are distinguished by the residue of \(2q_1+q_2\) modulo four, and the corresponding cosets of \(A_{\rm sh}\Z^2\) are shown in \Cref{fig:shear-ordinary-branches}(a). The black points form the image sublattice, with a primitive cell and its generating vectors indicated. For the kernel we have
\begin{equation}
\label{eq:shear-kernel}
  \KA=
  \left\{
    (0,0),\ \left(\tfrac12,0\right),\
    \left(\tfrac14,\tfrac12\right),\
    \left(\tfrac34,\tfrac12\right)
  \right\}
  \subset\T^2.
\end{equation}
The four predecessors are therefore not a Cartesian product of two independent binary choices.

Write \(x\in[0,1)^2\) for the representative of a torus point and \(A_{\rm sh}x=q+x^+\), where \(q\in\Z^2\) and \(x^+\in[0,1)^2\). The digit \(q\) is given by
\[
  q_2=\lfloor2x_2\rfloor,
  \qquad
  q_1=\lfloor2x_1+x_2\rfloor.
\]
The regions of constant \(q\) are the six polygons in \Cref{fig:shear-ordinary-branches}(b). On each of them the inverse branch is given by \(x=A_{\rm sh}^{-1}(x^++q)\). Two quotient classes occur on disconnected polygons: \((0,0)\equiv(2,0)\pmod{A_{\rm sh}\Z^2}\) and \((0,1)\equiv(2,1)\pmod{A_{\rm sh}\Z^2}\). The corresponding pairs meet across the torus seam. In particular, the six polygons give four inverse branches on the torus, as illustrated by the four marked predecessors of \([(1/2,1/2)]\).
\end{example}

\subsection{Examples of lattice refinement}
\label{ss:lattice-examples}

The preceding shear example concerns the geometry of the dilation. The following examples illustrate other choices of the dilation, the translation lattice and the output dimension.

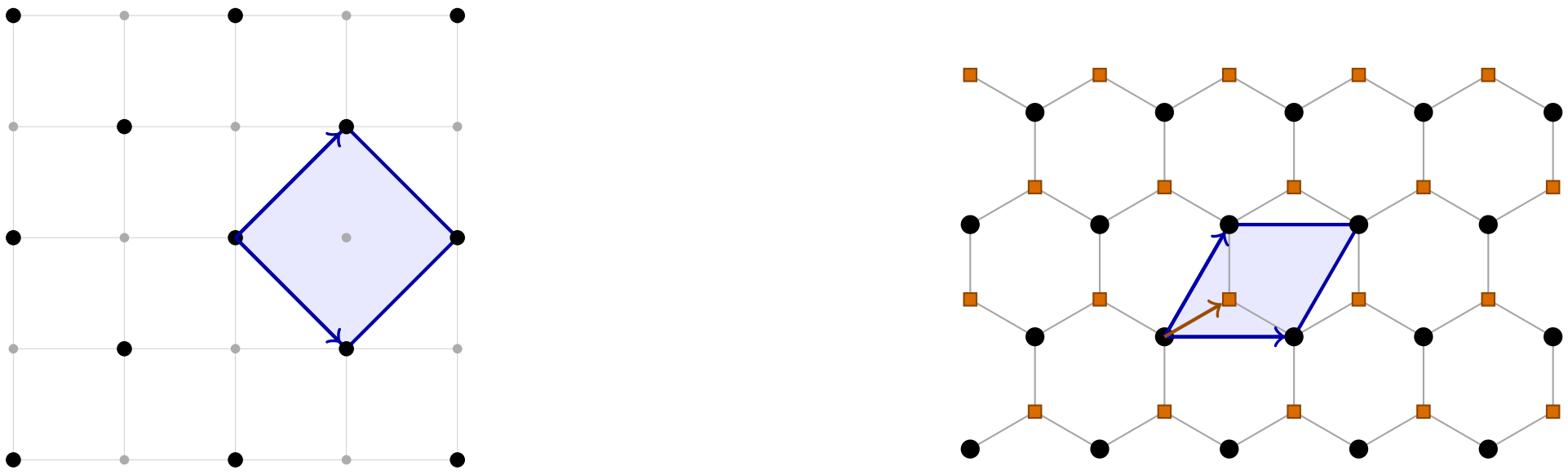
\begin{figure}[tb]
\centering
\begin{minipage}[b]{0.48\linewidth}\centering
\begin{tikzpicture}[x=0.9cm,y=0.9cm]
 \path[use as bounding box] (-2.25,-2.25) rectangle (2.25,2.25);
 \foreach \k in {-2,-1,0,1,2}{
  \draw[gray!35,very thin] (\k,-2)--(\k,2) (-2,\k)--(2,\k);
 }
 \filldraw[fill=blue!9,draw=blue!65!black,thick] (0,0)--(1,1)--(2,0)--(1,-1)--cycle;
 \foreach \i in {-2,-1,0,1,2}{\foreach \j in {-2,-1,0,1,2}{
  \pgfmathtruncatemacro{\parity}{mod(\i+\j,2)}
  \ifnum\parity=0\fill[black] (\i,\j) circle[radius=1.75pt];\else\fill[gray!65] (\i,\j) circle[radius=1.1pt];\fi
 }}
 \draw[->,blue!65!black,thick,shorten >=2pt] (0,0)--(1,1);
 \draw[->,blue!65!black,thick,shorten >=2pt] (0,0)--(1,-1);
\end{tikzpicture}\\[-0.3em]
{\small (a) Quincunx, \(Q\Z^2\)}
\end{minipage}\hfill
\begin{minipage}[b]{0.48\linewidth}\centering
\begin{tikzpicture}[scale=1.25]
 \path[use as bounding box] (-0.2cm,-0.25cm) rectangle (3.98cm,2.68cm);
 \begin{scope}[x={(0.84cm,0cm)},y={(0.42cm,0.727461cm)}]
  \filldraw[fill=blue!9,draw=blue!65!black,thick] (1,1)--(2,1)--(2,2)--(1,2)--cycle;
  \foreach \j in {0,1,2,3}{\foreach \i in {-2,-1,0,1,2,3,4,5}{
   \pgfmathtruncatemacro{\sitecol}{2*\i+\j}
   \ifnum\sitecol>-1\relax\ifnum\sitecol<10\relax
    \ifnum\sitecol<9\relax\draw[gray!70,thin] (\i,\j)--({\i+1/3},{\j+1/3});\fi
    \ifnum\sitecol>0\relax\draw[gray!70,thin] (\i,\j)--({\i-2/3},{\j+1/3});\fi
    \ifnum\j>0\relax\draw[gray!70,thin] (\i,\j)--({\i+1/3},{\j-2/3});\fi
   \fi\fi
  }}
  \foreach \j in {0,1,2,3}{\foreach \i in {-2,-1,0,1,2,3,4,5}{
   \pgfmathtruncatemacro{\sitecol}{2*\i+\j}
   \ifnum\sitecol>-1\relax\ifnum\sitecol<10\relax
    \fill[black] (\i,\j) circle[radius=1.75pt];
   \fi\fi
   \ifnum\sitecol>-2\relax\ifnum\sitecol<9\relax
    \node[fill=orange!85!black,draw=orange!55!black,inner sep=1.45pt,minimum size=0pt] at ({\i+1/3},{\j+1/3}) {};
   \fi\fi
  }}
  \draw[->,blue!65!black,thick,shorten >=2pt] (1,1)--(2,1);
  \draw[->,blue!65!black,thick,shorten >=2pt] (1,1)--(1,2);
  \draw[->,orange!60!black,thick,shorten >=2pt] (1,1)--({1+1/3},{1+1/3});
 \end{scope}
\end{tikzpicture}\\[-0.3em]
{\small (b) Honeycomb, \(\Lambda\cup(\Lambda+\delta)\)}
\end{minipage}
\caption{(a) The quincunx image sublattice. (b) The honeycomb motif on the triangular lattice. The shaded regions are primitive cells, and the arrows indicate their generating vectors and the motif offset.}
\label{fig:intro-lattices}
\end{figure}

\begin{example}[Tensor-product and quincunx dilations]
For the planar dyadic dilation \(2I_2\) on \(\Z^2\), the four shifts in \(\{0,1\}^2\) with scalar mask coefficients equal to one give \(4^n\) scaled copies of a seed supported in the unit square, with disjoint interiors of their supports. The stationary homogeneous scalar realization problem for arbitrary finite masks with a preserved rectangular window is covered by \cite{tensor}. For the quincunx dilation \(Q\) in \eqref{eq:intro-shear}, the image \(Q\Z^2\) consists of the integer pairs whose sum is even (see \Cref{fig:intro-lattices}(a)). For the blocked dyadic operator of \Cref{ex:reducible-dilations}, a rectangular window containing the mask support and the supports of the seed and its first iterate can be chosen invariant. After an integer translation of the window if necessary, the tensor-product result applies to both even and odd iterates, using the first iterate as seed in the latter case.

The quincunx dilation can also generate the right-triangle version of the Sierpi\'nski gasket. Alternate scalar masks with unit coefficients on \(\{0,e_1,e_2\}\) at even stages and on \(\{0\}\) at odd stages, where \(e_1,e_2\) are the standard basis vectors. Each two-step block then has dilation \(2I_2\) and mask \(\{0,e_1,e_2\}\), as in the triangular example below.
\end{example}

A change of lattice basis can also reduce a refinement rule with a nonrectangular translation lattice to a planar dyadic rule.

\begin{example}[Triangular lattice]
On the triangular lattice generated by \(a_1=(1,0)\) and \(a_2=(1/2,\sqrt{3}/2)\), consider
\[
  (Vg)(t)=g(2t)+g(2t-a_1)+g(2t-a_2).
\]
Let \(T\) be the closed triangle with vertices \(0,a_1,a_2\), and take a CPwL seed \(g\) positive in its interior and zero outside \(T\). The three maps \(t\mapsto(t+\lambda)/2\), \(\lambda\in\{0,a_1,a_2\}\), generate the usual polygonal approximations \(T_n\) to the Sierpi\'nski gasket. Since the summands are nonnegative, \(\supp V^ng=T_n\). The function \(V^ng\) is positive in the interiors of the \(3^n\) small triangles and vanishes on their boundaries. Its exact ReLU realization thus also gives, for \(\varepsilon>0\), a realization of
\[
  \min\{1,\varepsilon^{-1}V^ng\}
\]
at the same orders of width and depth. For fixed \(n\), these functions converge as \(\varepsilon\to0\) to the indicator of the union of the open small triangles, pointwise and in \(L^s(\R^2)\) for \(1\le s<\infty\). The latter convergence is also to the indicator of \(T_n\), since its boundary has measure zero. This is related to the approximation of fractal indicators for more general affine iterated function systems in \cite{dymfractal}. Starting from zero with \(g\) as a fixed additive forcing gives a sum of profiles at different scales.
\end{example}

Periodic motifs provide a reason to consider matrix masks even for scalar dilations.

\begin{example}[Honeycomb motif]
The honeycomb point set is \(\Lambda\cup(\Lambda+\delta)\), where \(\Lambda\) is the triangular lattice and \(\delta=(a_1+a_2)/3\) (see \Cref{fig:intro-lattices}(b), where circles represent \(\Lambda\), squares represent \(\Lambda+\delta\), and the thin bonds connect nearest neighbors). Assign the two sites of the motif to the two components of \(g=(g_0,g_1)^{\mathsf T}\). The nearest neighbors of a reference site of type zero are sites of type one in cells \(0,-a_1,-a_2\), and the reverse offsets are \(0,a_1,a_2\). These offsets give, for instance, a refinement rule with \(A=4I_2\) and matrix mask
\[
  C_0=\begin{pmatrix}1&1\\1&1\end{pmatrix},\qquad
  C_{-a_1}=C_{-a_2}=\begin{pmatrix}0&1\\0&0\end{pmatrix},\qquad
  C_{a_1}=C_{a_2}=\begin{pmatrix}0&0\\1&0\end{pmatrix}.
\]
All other mask matrices are zero. Since \(4\delta-\delta\in\Lambda\), the dilation maps the honeycomb point set into itself. The coupling of the two site types is carried by the matrix coefficients. If the components represent profiles relative to the two sites, the physical superposition is \(g_0(t)+g_1(t-\delta)\). Once a realization of the vector of profiles is available, two translated copies give the scalar readout with the same order of width and depth.

For nonnegative seeds with nonempty compact component supports, the support of each new component is a union of four images of the two preceding supports under maps \(t\mapsto(t+\lambda)/4\). The two supports converge in Hausdorff distance to a pair of compact sets, by contraction of this graph-directed iterated function system. Their Hausdorff dimension is at most one, by covering each limit set with at most \(4^n\) pieces of diameter \(O(4^{-n})\). The first limit set contains a Cantor set obtained by the two return maps \(t\mapsto t/16-a_i/4\), \(i=1,2\), which follow a cross-component transition with shift \(-a_i\) and one with shift zero.
\end{example}

More generally, several sites of a periodic motif or a finite internal state can be stacked into a vector-valued profile. For a stationary rule with common dilation \(A\), finitely many shifted arguments \(At-\lambda\), \(\lambda\in\Lambda\), and translation-independent coefficients between the components, this gives a block matrix mask. The motif offsets enter the mask.

\subsection{A common invariant support window}
\label{ss:invariant-window}

We consider nonautonomous refinement with the same lattice \(\Lambda\) and dilation \(A\) at every stage. Fix an output dimension \(p\ge1\), a nonempty finite set \(J_*\subset\Lambda\), mask matrices \(C_\lambda^{[r]}\in\R^{p\times p}\) for \(\lambda\in J_*\), and forcing profiles \(B_r:\R^d\to\R^p\), where \(r\ge0\). The stage operators are given by
\begin{equation}
\label{eq:intro-nonautonomous-operator}
  (V_rg)(t)=\sum_{\lambda\in J_*}C_\lambda^{[r]}g(At-\lambda),
  \qquad W_rg=V_rg+B_r.
\end{equation}
Stationary refinement corresponds to taking both the masks and the forcing independent of \(r\). We assume that the seed \(f:\R^d\to\R^p\) and the profiles \(B_r\) are CPwL maps supported in a common compact set \(K_{\rm data}\subset\R^d\). We now choose one support window for all stages.

\begin{proposition}[Invariant lattice-cell window]
\label{prop:invariant-window}
Let \(K_{\rm data}\subset\R^d\) be compact.  There exists a compact polyhedral set \(\Omega_*\), which is a finite union of closed lattice cells, such that \(K_{\rm data}\subset\operatorname{int}\Omega_*\) and
\begin{equation}
\label{eq:window-invariance}
  A^{-1}(\Omega_*+J_*)\subset\Omega_*.
\end{equation}
Consequently, every stage operator \(V_r\) with mask support contained in \(J_*\) satisfies
\[
  \supp g\subset\Omega_*
  \quad\Longrightarrow\quad
  \supp(V_rg)\subset\Omega_*.
\]
\end{proposition}

\begin{proof}
Since \(A\) is expansive, there is a norm \(\norm{\cdot}_*\) on \(\R^d\) and \(0<\vartheta<1\) such that \(\norm{A^{-1}v}_*\le\vartheta\norm v_*\).  Put
\[
  C_J:=\max_{\lambda\in J_*}\norm\lambda_*,
  \qquad
  C_L:=\sup_{u,v\in L[0,1]^d}\norm{u-v}_*.
\]
For \(R>0\), let \(B_R=\{v:\norm v_*\le R\}\), and let \(\Omega_R\) be the union of all closed lattice cells \(\lambda+L[0,1]^d\) meeting \(B_R\).  Then \(B_R\subset\Omega_R\subset B_{R+C_L}\).  Choose \(R\) so large that \(K_{\rm data}\Subset B_R\) and \(\vartheta(R+C_L+C_J)\le R\).  If \(At=x+\lambda\) with \(x\in\Omega_R\) and \(\lambda\in J_*\), then we have
\[
  \norm t_*
  \le
  \vartheta(\norm x_*+\norm\lambda_*)
  \le
  \vartheta(R+C_L+C_J)
  \le R.
\]
Thus \(t\in B_R\subset\Omega_R\), proving \eqref{eq:window-invariance}.  Since \(K_{\rm data}\Subset B_R\subset\Omega_R\), the required strict containment also holds.
\end{proof}

We fix the resulting window \(\Omega_*\) for the remainder of the paper.

\subsection{The residual local system}
\label{ss:primal-local-system}

Let \(E\) be the vector space of finitely supported sequences \(w=(w_\mu)_{\mu\in\Lambda}\) with \(w_\mu\in\R^p\).  For \(\kappa\in\Lambda\), define the lattice shift
\[
  (\mathsf S_\kappa w)_\mu:=w_{\mu+\kappa}.
\]
The residual local system is the quotient
\begin{equation}
\label{eq:residual-local-system}
  \cE:=(\R^d\times E)/\sim,
  \qquad
  (\tilde y,w)\sim(\tilde y+\kappa,\mathsf S_\kappa w).
\end{equation}
Its fiber over \(y\in\TA\) is denoted by \(\cE_y\).

Every compactly supported map \(g:\R^d\to\R^p\) determines an intrinsic section
\begin{equation}
\label{eq:section-sigma}
  \Sigma_g(y)
  :=
  \left[
    \tilde y,
    \bigl(g(\tilde y+\mu)\bigr)_{\mu\in\Lambda}
  \right]
  \in\cE_y,
\end{equation}
where \(\tilde y\) is any lift of \(y\).  The definition is independent of the lift by construction.

Fix a stage \(r\), a target residual \(y\), a target lift \(\tilde y\), and a source lift \(\tilde y^+\) of \(\rhoA(y)\).  There is a unique \(q\in\Lambda\) such that
\begin{equation}
\label{eq:branch-relation-intrinsic}
  A\tilde y=q+\tilde y^+.
\end{equation}
Define the infinite branch operator
\begin{equation}
\label{eq:infinite-stage-branch}
  (T_{q,r}^\infty w)_\mu
  :=
  \sum_{\nu\in\Lambda}
  C_{q+A\mu-\nu}^{[r]}w_\nu,
\end{equation}
with the convention \(C_\lambda^{[r]}=0\) for \(\lambda\notin J_*\).  The sum is finite.  Moreover, the output support is contained in \(A^{-1}(\supp w+J_*-q)\cap\Lambda\), which is finite because \(A\) is injective.  Thus \(T_{q,r}^\infty\) maps \(E\) into itself.

If the target lift is changed by \(a\in\Lambda\) and the source lift by \(b\in\Lambda\), then the branch label becomes \(q'=q+Aa-b\), and a direct reindexing gives
\begin{equation}
\label{eq:lift-covariance-stage}
  T_{q',r}^\infty\mathsf S_b
  =
  \mathsf S_a T_{q,r}^\infty.
\end{equation}
Hence \eqref{eq:infinite-stage-branch} descends to a well-defined intrinsic linear map
\begin{equation}
\label{eq:intrinsic-stage-map}
  \cT_y^{[r]}:\cE_{\rhoA(y)}\longrightarrow\cE_y.
\end{equation}

\begin{proposition}[Intrinsic cascade identity]
\label{prop:intrinsic-cascade}
For every compactly supported \(g:\R^d\to\R^p\), every stage \(r\), and every \(y\in\TA\), we have
\begin{equation}
\label{eq:intrinsic-cascade-identity}
  \Sigma_{V_rg}(y)
  =
  \cT_y^{[r]}\Sigma_g(\rhoA(y)).
\end{equation}
\end{proposition}

\begin{proof}
Use lifts related by \eqref{eq:branch-relation-intrinsic}.  For \(\mu\in\Lambda\), we have
\begin{align*}
  (V_rg)(\tilde y+\mu)
  &=
  \sum_{\lambda\in\Lambda}
  C_\lambda^{[r]}
  g(A\tilde y+A\mu-\lambda)
  =
  \sum_{\nu\in\Lambda}
  C_{q+A\mu-\nu}^{[r]}
  g(\tilde y^++\nu),
\end{align*}
where \(\nu=q+A\mu-\lambda\).  This is exactly \eqref{eq:infinite-stage-branch}.
\end{proof}

The physical support window determines which lattice coordinates can occur in a fiber representative.

\begin{definition}[Support-controlled fiber]
\label{def:support-controlled-fiber}
For \(y\in\TA\), let \(\cE_y^{\Omega_*}\subset\cE_y\) consist of those classes \([\tilde y,w]\) such that
\[
  w_\mu=0
  \quad\text{whenever}\quad
  \tilde y+\mu\notin\Omega_*.
\]
\end{definition}

The condition is lift independent by the shift relation.  If \(\supp g\subset\Omega_*\), then \(\Sigma_g(y)\in\cE_y^{\Omega_*}\) for every \(y\).

\begin{lemma}[Support preservation in the fibers]
\label{lem:support-controlled-preservation}
For every stage \(r\) and residual \(y\), we have
\[
  \cT_y^{[r]}\bigl(\cE_{\rhoA(y)}^{\Omega_*}\bigr)
  \subset
  \cE_y^{\Omega_*}.
\]
\end{lemma}

\begin{proof}
Use lifts satisfying \eqref{eq:branch-relation-intrinsic}.  If the \(\mu\)-coordinate of \(T_{q,r}^\infty w\) is nonzero, then for some \(\nu\) one has \(w_\nu\ne0\) and \(j:=q+A\mu-\nu\in J_*\).  The support condition gives \(\tilde y^++\nu\in\Omega_*\), while
\[
  A(\tilde y+\mu)
  =
  \tilde y^++\nu+j
  \in
  \Omega_*+J_*.
\]
By \eqref{eq:window-invariance}, \(\tilde y+\mu\in\Omega_*\).
\end{proof}

\subsection{An exact ReLU gate}
\label{ss:exact-switch}

We will use a gate that passes a bounded value at one selector endpoint and suppresses it at the other.  For \(R>0\), \(\theta\in[0,1]\), and \(z\in\R\), define
\begin{equation}
\label{eq:relu-gate}
  \Pi_R(\theta,z)
  :=
  \ReLU\bigl(z-R(1-\theta)\bigr)
  -
  \ReLU\bigl(-z-R(1-\theta)\bigr).
\end{equation}
For vectors the gate acts componentwise.  If \(\tau=R(1-\theta)\), the scalar output is \(z-\tau\) for \(z\ge\tau\), is \(z+\tau\) for \(z\le-\tau\), and is zero otherwise.  It therefore lies on the interval joining \(0\) and \(z\).  In particular, \(\Pi_R(1,z)=z\), \(\Pi_R(\theta,0)=0\), and \(|\Pi_R(\theta,z)|\le|z|\).  If \(|z|\le R\), then \(\Pi_R(0,z)=0\).

These sign and endpoint properties will let us recover a common safe value by taking extrema of gated candidates.  The candidate and selector variables enter only affine maps and ReLU gates.

\section{Polyhedral torus controller and the universal atlas}
\label{sec:torus-controller}

For a network realization of the intrinsic cascade, we need a Euclidean CPwL model of the residual torus map and finitely many local lifts whose safe regions cover the torus.  Both constructions are fixed by \((\Lambda,A)\) for all refinement depths and mask values.

\subsection{An exact polyhedral model of the residual torus}
\label{ss:polyhedral-controller}

Let \(\chi_L:\T^d\to\TA\) be the torus isomorphism \(\chi_L([x])=[Lx]\).  In these coordinates the residual map is \([x]\mapsto[Mx]\), where \(M=L^{-1}AL\in\Z^{d\times d}\).

Let \(\Gamma_1\subset\R^2\) be the boundary of the diamond with vertices \((1,0),(0,1),(-1,0),(0,-1)\).  Let \(e:\T\to\Gamma_1\) be the piecewise-affine homeomorphism taking \([0],[1/4],[1/2],[3/4]\) to these vertices in cyclic order.  Define
\begin{equation}
\label{eq:torus-embedding}
  \Gamma:=\Gamma_1^d\subset\R^{2d},
  \qquad
  \emb(\chi_L([x])):=\bigl(e([x_1]),\ldots,e([x_d])\bigr).
\end{equation}
Then \(\emb:\TA\to\Gamma\) is a PL homeomorphism, and \(\norm{\emb(y)}_\infty\le1\).

\begin{proposition}[Exact polyhedral residual controller]
\label{prop:polyhedral-controller}
There is a globally defined CPwL map \(\cF:\R^{2d}\to\R^{2d}\) such that
\begin{equation}
\label{eq:controller-semiconjugacy}
  \cF(\emb(y))=\emb(\rhoA(y)),
  \qquad y\in\TA.
\end{equation}
In particular, \(\cF(\Gamma)\subset\Gamma\).  Its architecture depends only on \((\Lambda,A)\).
\end{proposition}

\begin{proof}
On each product of quarter arcs of \(\T^d\), the embedding and its inverse are affine.  Subdivide such a product cell by the finitely many hyperplanes \((Mx)_j=k/4\) that meet it.  On the interior of every full-dimensional lifted cell the integer part of each \((Mx)_j\) and the quarter arc containing its residue are fixed.  Hence
\[
  x\longmapsto\bigl(e([(Mx)_1]),\ldots,e([(Mx)_d])\bigr)
\]
is affine there and extends affinely to the closed cell by continuity.  Thus \(\emb\circ\rhoA\circ\emb^{-1}\) is CPwL on the compact polyhedral complex \(\Gamma\).  Extend it globally by \Cref{rem:cpwl-facts}.
\end{proof}

For \(y_0=[t]\), the valid controller states are \(z_j(t):=\emb(\rhoA^j(y_0))=\cF^j(\emb(y_0))\).  On a fixed compact physical polyhedron \(P\subset\R^d\), the initialization \(t\mapsto\emb([t])\) is CPwL, because only finitely many lattice cells and quarter-cell pieces meet \(P\).

\subsection{Universal translated-cube atlases}
\label{ss:product-atlas}

We use a local branch formula only at points that stay a fixed positive distance from the chart seams.  Choose a finite set \(\cA\subset\R^d\) of chart centers and a margin \(0<\eta<1/2\).  For \(\alpha\in\cA\), define
\[
  \hat U_\alpha
  :=\prod_{j=1}^d(\alpha_j-1/2,\alpha_j+1/2),
  \qquad
  \hat K_\alpha
  :=\prod_{j=1}^d[\alpha_j-1/2+\eta,\alpha_j+1/2-\eta].
\]
Their images under \(x\mapsto\chi_L([x])\) are the chart \(U_\alpha\) and its safe set \(K_\alpha\).  The unique representative \(x_\alpha(y)\in\hat U_\alpha\) defines the lift \(\ell_\alpha(y):=Lx_\alpha(y)\).  We require the interiors of the safe sets to cover the torus, that is,
\begin{equation}
\label{eq:safe-interior-cover}
  \bigcup_{\alpha\in\cA}\operatorname{int}K_\alpha=\TA.
\end{equation}

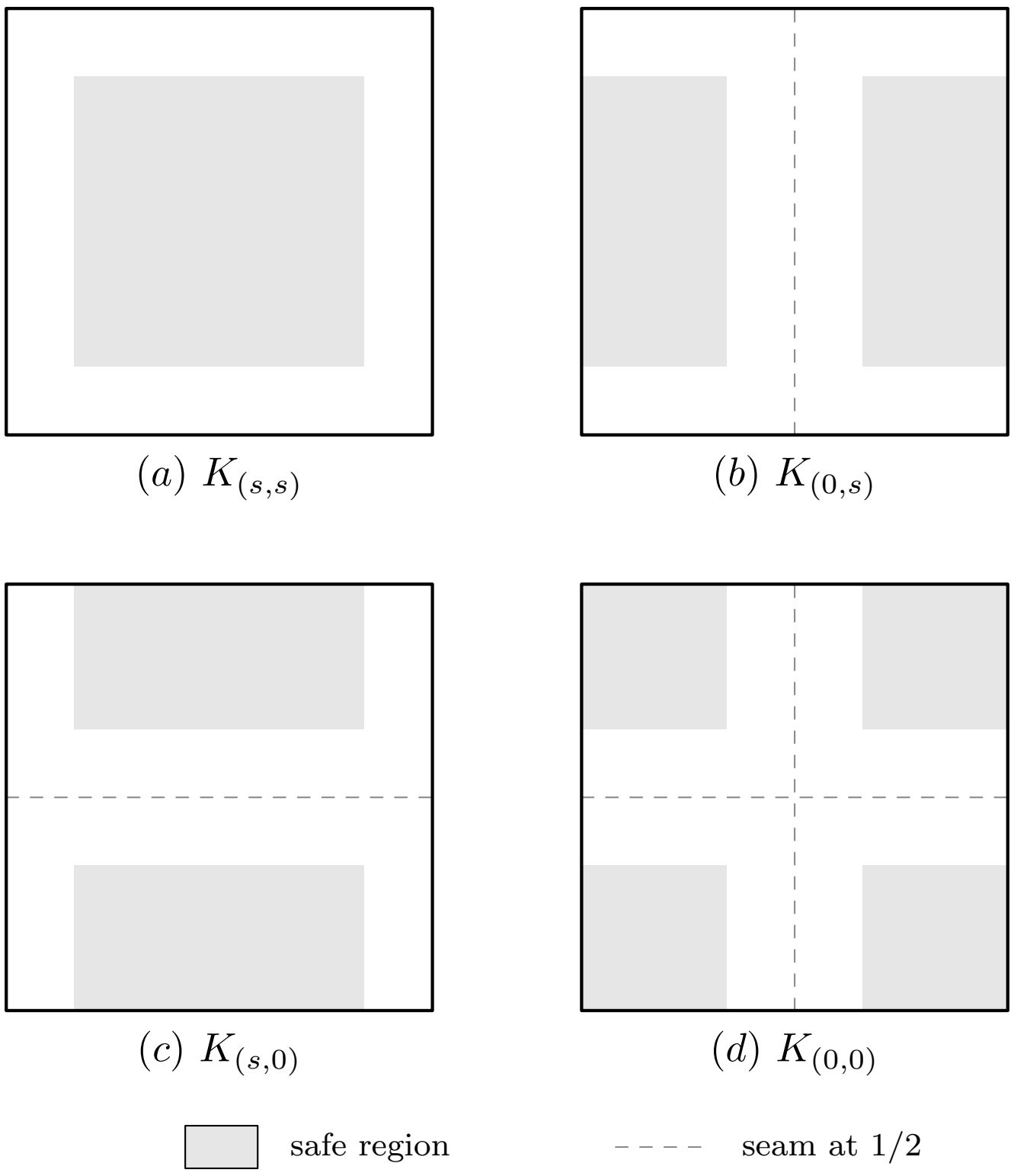
\begin{figure}[t]
\centering
\begin{tikzpicture}[x=3.7cm,y=3.7cm,line cap=round,line join=round]
\def\e{0.16}
\def\sep{1.35}

\begin{scope}[shift={(0,\sep)}]
  \fill[black!10] (\e,\e) rectangle (1-\e,1-\e);
  \draw[thick] (0,0) rectangle (1,1);
  \node[font=\small] at (0.5,-0.10) {$(a)\ K_{(s,s)}$};
\end{scope}

\begin{scope}[shift={(\sep,\sep)}]
  \fill[black!10] (0,\e) rectangle (0.5-\e,1-\e);
  \fill[black!10] (0.5+\e,\e) rectangle (1,1-\e);
  \draw[black!45,dashed] (0.5,0) -- (0.5,1);
  \draw[thick] (0,0) rectangle (1,1);
  \node[font=\small] at (0.5,-0.10) {$(b)\ K_{(0,s)}$};
\end{scope}

\begin{scope}[shift={(0,0)}]
  \fill[black!10] (\e,0) rectangle (1-\e,0.5-\e);
  \fill[black!10] (\e,0.5+\e) rectangle (1-\e,1);
  \draw[black!45,dashed] (0,0.5) -- (1,0.5);
  \draw[thick] (0,0) rectangle (1,1);
  \node[font=\small] at (0.5,-0.10) {$(c)\ K_{(s,0)}$};
\end{scope}

\begin{scope}[shift={(\sep,0)}]
  \fill[black!10] (0,0) rectangle (0.5-\e,0.5-\e);
  \fill[black!10] (0.5+\e,0) rectangle (1,0.5-\e);
  \fill[black!10] (0,0.5+\e) rectangle (0.5-\e,1);
  \fill[black!10] (0.5+\e,0.5+\e) rectangle (1,1);
  \draw[black!45,dashed] (0.5,0) -- (0.5,1);
  \draw[black!45,dashed] (0,0.5) -- (1,0.5);
  \draw[thick] (0,0) rectangle (1,1);
  \node[font=\small] at (0.5,-0.10) {$(d)\ K_{(0,0)}$};
\end{scope}

\fill[black!10] (0.42,-0.37) rectangle (0.59,-0.27);
\draw (0.42,-0.37) rectangle (0.59,-0.27);
\node[right,font=\scriptsize] at (0.63,-0.32) {safe region};
\draw[black!45,dashed] (1.43,-0.32) -- (1.65,-0.32);
\node[right,font=\scriptsize] at (1.69,-0.32) {seam at $1/2$};
\end{tikzpicture}
\caption{The four product charts in dimension two, with shaded safe sets and dashed interior seams.}
\label{fig:universal-product-atlas}
\end{figure}

The product choice is
\begin{equation}
\label{eq:atlas-labels}
  \cA_{\rm prod}:=\{0,s\}^d,
  \qquad s:=1/2,
  \qquad 0<\eta<1/4.
\end{equation}
In one coordinate, the center \(s\) has seam at \(0=1\) and safe interval \([\eta,1-\eta]\), while the center \(0\) has seam at \(1/2\) and safe set \([0,1/2-\eta]\cup[1/2+\eta,1]\).  Their interiors cover the circle, so the product safe interiors cover \(\TA\).  Figure~\ref{fig:universal-product-atlas} shows this choice in dimension two.

A diagonal choice uses \(d+1\) charts.

\begin{remark}[Diagonal charts]
\label{rem:diagonal-atlas}
With \(\mathbf1=(1,\ldots,1)\), take \(\cA_{\rm diag}:=\{(1/2+k/(d+1))\mathbf1:k=0,\ldots,d\}\) and \(0<\eta<1/(2(d+1))\).  The seam of chart \(k\) is at \(k/(d+1)\) in every coordinate.  Each coordinate can lie within closed circular distance \(\eta\) of at most one of these seams.  Thus the \(d\) coordinates exclude at most \(d\) charts, proving \eqref{eq:safe-interior-cover} for this \(d+1\)-chart family.

The number \(d+1\) is minimal even among arbitrary open covers whose members admit continuous local lifts. To see this, let \(\pi:\R^d\to\TA\) be the quotient map, and suppose \(U_1,\ldots,U_m\) cover \(\TA\), with continuous lifts \(s_i:U_i\to\R^d\). Take a continuous partition of unity \(\phi_i\) with supports compactly contained in the respective \(U_i\), and put \(h=\sum_i\phi_i s_i\), extending each term by zero outside \(U_i\).

The map \(y\mapsto y-\pi(h(y))\) is onto. Indeed, for any \(t\in\R^d\), the continuous map \(v\mapsto t+h(\pi(v))\) takes a sufficiently large closed ball centered at \(t\) into itself, and hence has a fixed point by Brouwer's theorem. On the other hand, for each \(y\) choose \(j\) with \(\phi_j(y)>0\). We have
\[
  y-\pi(h(y))
  =
  \pi\bigg(\sum_{i:\,\phi_i(y)>0}\phi_i(y)(s_j(y)-s_i(y))\bigg).
\]
All the differences in the sum belong to \(\Lambda\), and only finitely many occur, by boundedness of the lifts on the supports of the partition of unity. Thus the image of the map lies in the projection of a finite union of convex hulls of at most \(m\) lattice points. If \(m\le d\), these hulls have dimension less than \(d\), so their projections have measure zero in \(\TA\), contradicting surjectivity. We infer that \(m\ge d+1\).

The total network width depends also on the storage window and the branch geometry.
\end{remark}

In the construction below, we fix either atlas, or any finite family of these cube charts satisfying \eqref{eq:safe-interior-cover}, and denote its label set by \(\cA\). The choice of the atlas is independent of the dilation.

\subsection{Selection from a finite safe cover}
\label{ss:safe-selector-tree}

The selector uses only a finite safe cover and the interior-cover property \eqref{eq:safe-interior-cover}.  Choose fixed CPwL cutoffs \(\psi_\alpha:\R^{2d}\to[0,1]\) such that \(\psi_\alpha(\emb(y))>0\) implies \(y\in\operatorname{int}K_\alpha\), and \(\max_\alpha\psi_\alpha(\emb(y))=1\) for every \(y\).

To construct the cutoffs, triangulate \(\Gamma\) finely enough that each closed vertex star lies in one embedded safe interior.  Assign each vertex to one such chart, and let \(\varphi_\alpha\) be the sum of the barycentric hat functions assigned to \(\alpha\).  Then \(\sum_\alpha\varphi_\alpha=1\), and \(\varphi_\alpha>0\) only inside that safe set.  On \(\Gamma\), put \(\psi_\alpha=\min\{1,|\cA|\varphi_\alpha\}\).  At least one cutoff equals one at each point.  Extend these functions with finitely many affine pieces and clamp them to \([0,1]\).  This argument applies to any finite safe cover whose relative interiors cover a compact finite polyhedral complex.

\begin{proposition}[Safe chart selector]
\label{prop:safe-chart-selector}
For \(R>0\), there is a CPwL map \(\operatorname{Sel}_R:\R^{2d}\times(\R^N)^{\cA}\to\R^N\) with fixed ReLU architecture and coefficients bounded by \(C(1+R)\), where \(C\) and the architecture depend only on the fixed cutoffs and \(N\).  For every ambient \(z\) and every family with \(\norm{Y_\alpha}_\infty\le R\), it satisfies
\begin{equation}
\label{eq:selector-range}
  \norm{\operatorname{Sel}_R(z,(Y_\alpha)_\alpha)}_\infty\le R.
\end{equation}
Under the same bound on all candidates, if \(z=\emb(y)\) and every candidate with \(y\in K_\alpha\) equals one common vector \(Y\), then the selector returns \(Y\).  It also satisfies \(\operatorname{Sel}_R(z,0)=0\).
\end{proposition}

\begin{proof}
Put \(H_\alpha:=\Pi_R(\psi_\alpha(z),Y_\alpha)\), and define all extrema componentwise by
\begin{equation}
\label{eq:finite-cover-selector}
  \operatorname{Sel}_R(z,(Y_\alpha)_\alpha)
  :=\max\{0,\max_\alpha H_\alpha\}
    +\min\{0,\min_\alpha H_\alpha\}.
\end{equation}
Every gated coordinate lies in \([-R,R]\).  The two terms lie in \([0,R]\) and \([-R,0]\), respectively, which proves \eqref{eq:selector-range} without an agreement assumption.

On a valid input with safe agreement, a zero cutoff kills its candidate, including every unsafe candidate.  A positive cutoff gates the common value \(Y\), so each gated coordinate lies between zero and the corresponding coordinate of \(Y\).  Some cutoff equals one and supplies \(Y\) itself.  The positive maximum and negative minimum therefore recover \(Y\) coordinatewise.  Zero preservation follows from the gate identity.  Finally, finite maxima and minima have fixed ReLU realizations, for instance \(\max\{u,v\}=\ReLU(u-v)+v\).  Only the gate coefficients depend on \(R\), giving the claimed bound.
\end{proof}

\subsection{Source--target branch cells}
\label{ss:branch-cells}

A branch action involves two lifts, one at each end of a residual step.  Let \(\alpha,\beta\in\cA\), where \(\beta\) is the target chart over \(y\) and \(\alpha\) is the source chart over \(\rhoA(y)\).  For \(k\in\Z^d\), define
\begin{equation}
\label{eq:branch-cell}
  \hat P_{\alpha,\beta,k}
  :=
  \{x\in\hat K_\beta:Mx-k\in\hat K_\alpha\}.
\end{equation}
Its torus image is denoted by \(P_{\alpha,\beta,k}\).

\begin{proposition}[Finite branch decomposition]
\label{prop:branch-decomposition}
For each chart pair \((\alpha,\beta)\), only finitely many lifted cells \(\hat P_{\alpha,\beta,k}\) are nonempty, and each is a compact convex polyhedron.  Their torus images \(P_{\alpha,\beta,k}\) are pairwise disjoint compact polyhedral sets and cover
\[
  \{y\in K_\beta:\rhoA(y)\in K_\alpha\}.
\]
On \(P_{\alpha,\beta,k}\), the branch relation is
\begin{equation}
\label{eq:chart-branch-relation}
  A\ell_\beta(y)=q+\ell_\alpha(\rhoA(y)),
  \qquad q=Lk.
\end{equation}
\end{proposition}

\begin{proof}
The set \(M\hat K_\beta\) is bounded, so only finitely many integer vectors \(k\) can satisfy
\[
  (M\hat K_\beta-k)\cap\hat K_\alpha\ne\varnothing.
\]
For each such \(k\), the set \(\hat P_{\alpha,\beta,k}\) is the intersection of the convex box \(\hat K_\beta\) with \(M^{-1}(k+\hat K_\alpha)\), hence is compact and convex.  Distinct \(k\)'s give disjoint sets because every coordinate width of \(\hat K_\alpha\) is \(1-2\eta<1\): if one point belonged to two branch cells, then \(Mx-k\) and \(Mx-k'\) would be two points of \(\hat K_\alpha\) differing by the nonzero integer vector \(k'-k\), which is impossible.

Conversely, if \(y\in K_\beta\) and \(\rhoA(y)\in K_\alpha\), the chosen coordinate representatives satisfy \([Mx_\beta(y)]=[x_\alpha(\rhoA(y))]\), so there is a unique \(k\in\Z^d\) with \(Mx_\beta(y)-k=x_\alpha(\rhoA(y))\).  This gives the cover and \eqref{eq:chart-branch-relation}.
\end{proof}

Let \(\mathscr Q\subset\Lambda\) be the finite set of branch labels that occur for some chart pair.  If a label \(q\in\mathscr Q\) occurs for the pair \((\alpha,\beta)\), choose a CPwL plateau
\begin{equation}
\label{eq:branch-plateau}
  \chi_{\alpha,\beta,q}:\R^{2d}\to[0,1]
\end{equation}
that equals one on the corresponding embedded branch cell and zero on every other branch cell for the same chart pair.  The transition region can be placed outside the union of the embedded branch cells for that pair.  If \(q\) does not occur for that pair, set \(\chi_{\alpha,\beta,q}\equiv0\).  Such plateaus are obtained by a finite common triangulation of \(\Gamma\).  Assign values in \([0,1]\) at all vertices, extend globally as a CPwL function, and compose with the scalar clamp \(s\mapsto\ReLU(s)-\ReLU(s-1)\).  The resulting global plateau remains \([0,1]\)-valued.

\section{Finite windows and primal atlas transport}
\label{sec:finite-atlas}

We now reduce the intrinsic fiber recursion to one fixed finite Euclidean state.  Compact physical support alone supplies the finite window required for primal transport.

\subsection{The storage window and canonical chart representatives}
\label{ss:storage-window}

In a safe chart, only lattice indices whose translated safe lift meets the support window can carry nonzero coordinates.  We therefore define
\begin{equation}
\label{eq:storage-window}
  I
  :=
  \bigcup_{\alpha\in\cA}
  \left\{
    \mu\in\Lambda:
    (\ell_\alpha(K_\alpha)+\mu)\cap\Omega_*\ne\varnothing
  \right\}.
\end{equation}
The set \(I\) is finite.  If \(y\in K_\alpha\) and \(\Xi\in\cE_y^{\Omega_*}\), then the infinite representative of \(\Xi\) in the lift \(\ell_\alpha(y)\) vanishes outside \(I\).

For such a fiber element define its canonical finite chart window
\begin{equation}
\label{eq:canonical-rep}
  \Rep_\alpha(y,\Xi)
  :=
  (w_\mu)_{\mu\in I}
  \in(\R^p)^I,
\end{equation}
where \([\ell_\alpha(y),w]=\Xi\).  These finite windows are chart-dependent restrictions of the intrinsic infinite representatives.  We store one such window for each chart and let
\begin{equation}
\label{eq:atlas-state-space}
  X:=\left((\R^p)^I\right)^{\cA},
  \qquad
  \norm U_\infty:=\max_{\alpha\in\cA}\norm{u_\alpha}_\infty
\end{equation}
for \(U=(u_\alpha)_{\alpha\in\cA}\).

\begin{definition}[Safe-exact primal atlas state]
\label{def:safe-exact}
An atlas state \(U\in X\) is \emph{safe-exact over \(y\)} with witness \(\Xi\in\cE_y^{\Omega_*}\) if
\begin{equation}
\label{eq:safe-exact}
  u_\alpha=\Rep_\alpha(y,\Xi)
  \qquad
  \text{for every }\alpha\text{ with }y\in K_\alpha.
\end{equation}
Components corresponding to unsafe charts are unconstrained.
\end{definition}

If \(U,U'\) are safe-exact over the same residual with witnesses \(\Xi,\Xi'\), then \(aU+bU'\) is safe-exact with witness \(a\Xi+b\Xi'\).

\subsection{Exactness on the storage set}
\label{ss:full-window-exactness}

We first restrict the infinite branch operators to the storage set and establish their exactness on canonical windows.  For a stage \(r\), branch label \(q\in\mathscr Q\), and \(w\in(\R^p)^I\), define
\begin{equation}
\label{eq:finite-stage-branch}
  (T_{q,r}^I w)_\mu
  :=
  \sum_{\nu\in I}
  C_{q+A\mu-\nu}^{[r]}w_\nu,
  \qquad \mu\in I.
\end{equation}
We write \(T_{\alpha,\beta,q,r}^I\) when the source chart \(\alpha\) and target chart \(\beta\) should be visible in the notation.  Numerically it is the same matrix.

\begin{proposition}[Full-window local exactness]
\label{prop:full-window-exactness}
Let \(y\in K_\beta\), let \(\rhoA(y)\in K_\alpha\), and suppose
\[
  A\ell_\beta(y)=q+\ell_\alpha(\rhoA(y)).
\]
If \(\Xi^+\in\cE_{\rhoA(y)}^{\Omega_*}\), then we have
\begin{equation}
\label{eq:full-window-local-exactness}
  T_{\alpha,\beta,q,r}^I
  \Rep_\alpha(\rhoA(y),\Xi^+)
  =
  \Rep_\beta\bigl(y,\cT_y^{[r]}\Xi^+\bigr)
\end{equation}
on the whole storage set \(I\).
\end{proposition}

\begin{proof}
Let \(w^\infty\) be the infinite source representative in chart \(\alpha\).  Since \(\Xi^+\) is support controlled and \(\rhoA(y)\in K_\alpha\), the definition of \(I\) gives \(w_\nu^\infty=0\) for \(\nu\notin I\).  Hence for every \(\mu\in I\) we have
\[
  \sum_{\nu\in I}C_{q+A\mu-\nu}^{[r]}w_\nu^\infty
  =
  \sum_{\nu\in\Lambda}C_{q+A\mu-\nu}^{[r]}w_\nu^\infty.
\]
The right-hand side is the \(\mu\)-coordinate of the infinite branch update \(T_{q,r}^\infty w^\infty\), which represents \(\cT_y^{[r]}\Xi^+\) in chart \(\beta\).  Restriction to \(I\) gives \eqref{eq:full-window-local-exactness}.
\end{proof}

In particular, for a fixed target lift the transported window is independent of the choice of a safe source chart.

\begin{corollary}[Agreement on overlaps]
\label{cor:primal-overlap}
Fix a target chart \(\beta\) safe at \(y\), and let \(\alpha,\alpha'\) be two source charts safe at \(\rhoA(y)\), with corresponding labels \(q,q'\).  If \(\Xi^+\in\cE_{\rhoA(y)}^{\Omega_*}\), then we have
\[
  T_{\alpha,\beta,q,r}^I\Rep_\alpha(\rhoA(y),\Xi^+)
  =
  T_{\alpha',\beta,q',r}^I\Rep_{\alpha'}(\rhoA(y),\Xi^+).
\]
Both sides equal the canonical target window of \(\cT_y^{[r]}\Xi^+\).
\end{corollary}

The selector will be applied directly to the transported windows in the fixed target chart.

\subsection{Chartwise section readout}
\label{ss:chartwise-readout}

The terminal seed and the stage forcing profiles must be presented as atlas states.  Let \(g:\R^d\to\R^p\) be a fixed compactly supported CPwL map with \(\supp g\subset\Omega_*\).  For each chart \(\alpha\), fix once and for all a global CPwL extension \(\hat\ell_\alpha:\R^{2d}\to\R^d\) of the map \(\emb(y)\mapsto\ell_\alpha(y)\) from \(\emb(K_\alpha)\).  Define
\[
  \bigl(\cR_g(z)\bigr)_\alpha
  :=
  \bigl(g(\hat\ell_\alpha(z)+\mu)\bigr)_{\mu\in I},
  \qquad z\in\R^{2d}.
\]
This is a globally defined CPwL atlas tuple.

\begin{proposition}[Chartwise section readout]
\label{prop:chartwise-readout}
The map \(\cR_g:\R^{2d}\to X\) is safe-exact over \(y\) with witness \(\Sigma_g(y)\) when evaluated at \(\emb(y)\).  It satisfies \(\norm{\cR_g(z)}_\infty\le\norm g_\infty\) for every ambient \(z\), and
\begin{equation}
\label{eq:readout-bound}
  \sup_{z\in\Gamma}\norm{\cR_g(z)}_\infty=\norm g_\infty.
\end{equation}
If \(g\) has an exact ReLU realization of width \(w_g\) and depth \(\ell_g\), then \(\cR_g\) has one of width at most \(Cw_g\) and depth at most \(C+\ell_g\), where \(C\) depends only on the fixed lifts, \(I\), and \(p\).
\end{proposition}

\begin{proof}
If \(y\in K_\alpha\), then \(\hat\ell_\alpha(\emb(y))=\ell_\alpha(y)\), so the \(\alpha\)-component is \(\Rep_\alpha(y,\Sigma_g(y))\).  Every component of the tuple is a value of \(g\), which gives the global upper bound.  If \(g\ne0\), choose \(t\) with \(\norm{g(t)}_\infty=\norm g_\infty\), and a safe chart at \([t]\).  Since \(t\in\supp g\subset\Omega_*\), its carry \(\mu=t-\ell_\alpha([t])\) belongs to \(I\).  The corresponding coordinate of \(\cR_g(\emb([t]))\) is \(g(t)\), proving equality.  The case \(g=0\) is immediate.

To realize the readout, compute the finitely many fixed maps \(z\mapsto\hat\ell_\alpha(z)+\mu\) and apply parallel copies of the chosen network for \(g\).  Signed-channel interfaces give the stated additive depth and fixed-factor width bounds while keeping the numerical coefficients of the chosen network separate from those of the fixed maps.
\end{proof}

\subsection{Atlas transport}
\label{ss:stage-transport}

The gate scales at a given stage must control all the branch candidates, including those corresponding to unsafe charts.  Let
\begin{equation}
\label{eq:stage-mask-norm}
  m_r:=\max_{\lambda\in J_*}\norm{C_\lambda^{[r]}}_{\infty\to\infty}.
\end{equation} Each row of the branch matrix uses at most one block for each mask index.  Thus we have
\begin{equation}
\label{eq:branch-matrix-bound}
  \max_{q\in\mathscr Q}\norm{T_{q,r}^I}_{\infty\to\infty}
  \le |J_*|m_r.
\end{equation}

For a chart pair \((\alpha,\beta)\), define the local branch module
\begin{equation}
\label{eq:local-stage-module}
  \mathscr U_{\alpha,\beta,r}(z,u)
  :=
  \sum_{q\in\mathscr Q}
  \Pi_{R_r}
  \left(
    \chi_{\alpha,\beta,q}(z),
    T_{\alpha,\beta,q,r}^Iu
  \right),
\end{equation}
where the gate acts componentwise and \(R_r:=\max\{1,|J_*|m_r\}\).  For \(\norm u_\infty\le1\), the module is exact at \(z\in\emb(P_{\alpha,\beta,k})\): exactly one plateau equals one and the others vanish, giving \(T_{\alpha,\beta,q,r}^Iu\) for \(q=Lk\).  For every ambient \(z\) and \(\norm u_\infty\le1\), the gate contraction gives \(\norm{\mathscr U_{\alpha,\beta,r}(z,u)}_\infty\le G_r\), where \(G_r:=|\mathscr Q|R_r\).

For a fixed target chart \(\beta\), combine the source-chart candidates using the safe selector evaluated at the \emph{source residual} \(\rhoA(y)\).  Thus, with \(z=\emb(y)\), define
\begin{equation}
\label{eq:stage-transport-component}
  \bigl(\mathscr T_r(z,U)\bigr)_\beta
  :=
  \operatorname{Sel}_{G_r}
  \left(
    \cF(z),
    \bigl(\mathscr U_{\alpha,\beta,r}(z,u_\alpha)\bigr)_{\alpha\in\cA}
  \right).
\end{equation}
Repeating this for every target chart gives a globally defined CPwL map
\begin{equation}
\label{eq:stage-transport-map}
  \mathscr T_r:\R^{2d}\times X\longrightarrow X.
\end{equation}

\begin{proposition}[Atlas transport on the unit ball]
\label{prop:unit-transport}
There is a constant \(C_{\rm at}\ge1\), depending only on \((\Lambda,A)\), the common mask support \(J_*\), the atlas, and \(I\), such that the following hold for every stage \(r\).
\begin{enumerate}[label=(\roman*),leftmargin=2em]
  \item the architecture of \(\mathscr T_r\) is independent of \(r\), and its weights and biases are bounded by \(C_{\rm at}(1+m_r)\);
  \item if \(z=\emb(y)\), \(\norm{U^+}_\infty\le1\), and \(U^+\) is safe-exact over \(\rhoA(y)\) with witness \(\Xi^+\in\cE_{\rhoA(y)}^{\Omega_*}\), then \(\mathscr T_r(z,U^+)\) is safe-exact over \(y\) with witness \(\cT_y^{[r]}\Xi^+\);
  \item for \(z\in\Gamma\) and all \(U^+\) with \(\norm{U^+}_\infty\le1\), we have
  \begin{equation}
  \label{eq:transport-norm-bound}
    \norm{\mathscr T_r(z,U^+)}_\infty
    \le
    G_r,
    \qquad
    G_r=|\mathscr Q|\max\{1,|J_*|m_r\}.
  \end{equation}
\end{enumerate}
Moreover, \(\mathscr T_r(z,0)=0\).
\end{proposition}

\begin{proof}
Fix a valid residual \(z=\emb(y)\) and a target chart \(\beta\) safe at \(y\).  For every source chart \(\alpha\), form \(Y_{\alpha,\beta}:=\mathscr U_{\alpha,\beta,r}(z,u_\alpha^+)\).  If \(y\in K_\beta\) and \(\rhoA(y)\in K_\alpha\), then the branch plateau identifies the unique branch for the chart pair and \Cref{prop:full-window-exactness} gives
\[
  Y_{\alpha,\beta}
  =
  \Rep_\beta\bigl(y,\cT_y^{[r]}\Xi^+\bigr).
\]
Hence all source-chart candidates that are safe at \(\rhoA(y)\) have the same value, by \Cref{cor:primal-overlap}.  Apply \Cref{prop:safe-chart-selector} at the source residual \(\cF(z)\) to obtain that common value.  Doing this for every safe \(\beta\) proves safe exactness of the output.

Every candidate has norm at most \(G_r\), including candidates for unsafe source or target charts.  The selector estimate \eqref{eq:selector-range} therefore gives \eqref{eq:transport-norm-bound}.  The branch matrices, gate scales, and selector coefficients are bounded by \(C(1+m_r)\), and their architectures are fixed.  Retaining separate module interfaces gives the same bound for the whole transport.  Choose \(C_{\rm at}\) large enough for this coefficient bound and for \(G_r\le C_{\rm at}(1+m_r)\).  Every gate and the selector vanish on zero candidates, so the transport preserves zero.
\end{proof}

\section{The residual memory}
\label{sec:memory}

Primal evaluation requires the residual orbit in reverse order.  A point in the image of the finite covering \(\rhoA\) has several predecessors.  We augment the controller with a fixed memory coordinate that distinguishes these predecessors and makes exact backward replay possible.

\subsection{Uniform predecessor separation}
\label{ss:predecessor-separation}

To distinguish the predecessors by means of the memory coordinate, we need a uniform positive lower bound on the distance between their images under \(\emb\).

\begin{lemma}[Uniform predecessor separation]
\label{lem:predecessor-separation}
The number
\begin{equation}
\label{eq:delta-star}
  \delta_*
  :=
  \min_{\kappa\in\KA\setminus\{0\}}
  \min_{y\in\TA}
  \norm{\emb(y+\kappa)-\emb(y)}_\infty
\end{equation}
is strictly positive.
\end{lemma}

\begin{proof}
For a fixed nonzero \(\kappa\in\KA\), translation by \(\kappa\) has no fixed point on \(\TA\).  Since \(\emb\) is injective, the displayed difference is therefore a positive continuous function of \(y\).  Compactness gives a positive minimum, and \(\KA\setminus\{0\}\) is finite.
\end{proof}

The four shear predecessors computed above give an explicit value of the separation constant.

\begin{example}[Predecessor separation for the shear]
\label{ex:shear-memory}
For the shear kernel \eqref{eq:shear-kernel}, every nonzero predecessor difference includes a half-period displacement in at least one coordinate.  The diamond embedding satisfies \(e([t+1/2])=-e([t])\) and \(\norm{e([t])}_\infty\ge1/2\), so \(\delta_*\ge1\).  Equality is attained by the displacement \((1/2,0)\) at \(y=[(1/8,0)]\), giving \(\delta_*=1\).  One possible choice of the memory constants below is \(a=1/8\), \(b=1/2\).
\end{example}

\subsection{The memory map and its inverse}
\label{ss:memory-map}

The residual-memory construction of \cite{affine1d} extends to the polyhedral torus as follows.  Let \(D:=2d\), let \(C_D=[-1,1]^D\), and set
\[
  Z:=\Gamma\times C_D\subset\R^{2D}.
\]
Choose constants \(a,b>0\) such that
\begin{equation}
\label{eq:memory-constants}
  a+b\le1,
  \qquad
  2a<b\delta_*.
\end{equation}
Define
\begin{equation}
\label{eq:memory-map}
  \cM(z,m)
  :=
  \bigl(\cF(z),\,bz+am\bigr),
  \qquad (z,m)\in Z.
\end{equation}

\begin{theorem}[Injective residual-memory lift]
\label{thm:memory-lift}
The map \(\cM\) sends \(Z\) into itself and is injective on \(Z\). For any \(0<\eta<(b\delta_*-2a)/2\), its inverse on \(\cM(Z)\) admits a global CPwL extension \(\cP:\R^{2D}\to\R^{2D}\) satisfying
\begin{equation}
\label{eq:memory-inverse}
  \cP\bigl(\cF(z),bz+am+e\bigr)
  =\bigl(z,m+e/a\bigr),
  \qquad (z,m)\in Z,\quad \norm e_\infty\le\eta.
\end{equation}
\end{theorem}

\begin{proof}
If \((z,m)\in Z\), then \(\cF(z)\in\Gamma\) and
\[
  \norm{bz+am}_\infty
  \le b+a\le1,
\]
so \(\cM(Z)\subset Z\).

Use the same formula \eqref{eq:memory-map} to define \(\cM\) on \(Z_\eta:=\Gamma\times\bigl((1+\eta/a)C_D\bigr)\). Suppose that two points \((\emb(y),m)\) and \((\emb(y'),m')\) of \(Z_\eta\) have the same image. Equality of the first components gives \(\rhoA(y)=\rhoA(y')\), so \(y'=y+\kappa\) for some \(\kappa\in\KA\). If \(\kappa\ne0\), equality of the memory components implies
\[
  b\bigl(\emb(y)-\emb(y+\kappa)\bigr)=a(m'-m),
\]
and hence \(b\delta_*\le 2(a+\eta)\), contrary to the choice of \(\eta\). Thus \(y'=y\), and then \(m'=m\).

Choose a finite triangulation of \(Z_\eta\) refining the subdivision on which \(\cF\) is affine.  The map \(\cM\) is affine on every simplex.  Global injectivity implies
\[
  \cM(\sigma)\cap\cM(\tau)=\cM(\sigma\cap\tau),
\]
so the image simplices form a finite polyhedral complex on \(\cM(Z_\eta)\). The affine inverses agree on intersections, giving a CPwL inverse on \(\cM(Z_\eta)\). Extend it globally by \Cref{rem:cpwl-facts}. Since \((z,m+e/a)\in Z_\eta\) for \((z,m)\in Z\) and \(\norm e_\infty\le\eta\), we obtain \eqref{eq:memory-inverse}.
\end{proof}

\subsection{Exact backward replay}
\label{ss:memory-replay}

The inverse is available at every step of an orbit starting in the valid memory space.  For \(y_0\in\TA\), define
\begin{equation}
\label{eq:valid-memory-orbit}
  Z_0(y_0):=(\emb(y_0),0),
  \qquad
  Z_{j+1}(y_0):=\cM(Z_j(y_0)).
\end{equation}
The first component of \(Z_j(y_0)\) is \(\emb(\rhoA^j(y_0))\).

\begin{corollary}[Exact backward replay]
\label{cor:backward-playback}
For \(0\le k\le n\), we have
\[
  \cP^kZ_n(y_0)=Z_{n-k}(y_0).
\]
\end{corollary}

\begin{proof}
Every state \(Z_j\) lies in \(Z\), and \(\cP\cM\) is the identity there.  Thus \(\cP Z_{j+1}=Z_j\), and iteration gives the claim.
\end{proof}

For fixed \(z\), we have \(\cM^n(z,m)-\cM^n(z,m')=(0,a^n(m-m'))\), so \(\operatorname{Lip}(\cP^n|_{\cM^n(Z)})\ge a^{-n}\). Even with zero initial memory, recovery of the initial residual alone is exponentially ill-conditioned. Indeed, for \(y\in\TA\) and \(0\ne\kappa\in\KA\), the residual orbits of \(y\) and \(y+\kappa\) coincide after one step. Hence for \(n\ge1\) we have
\begin{equation}
\label{eq:initialized-memory-difference}
  Z_n(y+\kappa)-Z_n(y)
  =\bigl(0,ba^{n-1}(\emb(y+\kappa)-\emb(y))\bigr).
\end{equation}
Applying \Cref{cor:backward-playback} to these two states gives
\begin{equation}
\label{eq:initialized-replay-bound}
  \operatorname{Lip}\bigl((\operatorname{pr}_1\circ\cP^n)|_{Z_n(\TA)}\bigr)
  \ge \frac{1}{ba^{n-1}}.
\end{equation}

Suppose now that only the terminal memory is perturbed, by a vector \(e\). If \(\norm e_\infty\le\eta a^{n-1}\), then \eqref{eq:memory-inverse} recovers every residual exactly, since the memory error before the \(k\)-th backward step is \(a^{1-k}e\), \(1\le k\le n\). The order \(a^{n-1}\) is sharp. Indeed, choose \(y,\kappa\) attaining the minimum in \eqref{eq:delta-star}. By \eqref{eq:initialized-memory-difference}, the midpoint of the two terminal states differs from each only in the memory coordinate, by \(b\delta_*a^{n-1}/2\) in the max norm. At this midpoint one cannot distinguish the two initial residuals.

\section{Backward Horner recursion and the main theorem}
\label{sec:horner-main}

In the homogeneous constructions of \cite{refinable,loop,tensor,frame1d}, a covector can be propagated forward along the residual orbit for a pairing with the terminal profile. The corresponding forward expansion for affine refinement involves intermediate pairings with state-dependent forcing sections. In the backward primal recursion, the forcing sections enter by addition. The memory lift supplies the residual points in the required order.

\subsection{The intrinsic Horner recursion}
\label{ss:horner-identity}

For level-dependent masks and forcing, the physical refinement stages and the residual-time indices must be distinguished.  For the stage operators \(V_r,W_r\) of Section~\ref{ss:invariant-window}, define
\begin{equation}
\label{eq:gamma-recursion}
  \gamma_0:=f,
  \qquad
  \gamma_{r+1}:=W_r\gamma_r=V_r\gamma_r+B_r.
\end{equation}
By construction of \(\Omega_*\), every \(\gamma_r\) is supported in \(\Omega_*\).

Fix a horizon \(n\ge1\) and an initial residual \(y_0\in\TA\).  Set \(y_j:=\rhoA^j(y_0)\) and, for \(0\le j<n\), define the physical stage used at backward residual time \(j\) by
\[
  r(j):=n-1-j.
\]
Define intrinsic tail values
\begin{equation}
\label{eq:intrinsic-horner-state}
  \Xi_j:=\Sigma_{\gamma_{n-j}}(y_j),
  \qquad j=0,\ldots,n.
\end{equation}

\begin{lemma}[Nonautonomous Horner identity]
\label{lem:nonautonomous-horner}
The intrinsic states satisfy
\begin{equation}
\label{eq:horner-terminal}
  \Xi_n=\Sigma_f(y_n),
\end{equation}
and, for \(0\le j<n\),
\begin{equation}
\label{eq:horner-recursion}
  \Xi_j
  =
  \Sigma_{B_{r(j)}}(y_j)
  +
  \cT_{y_j}^{[r(j)]}\Xi_{j+1}.
\end{equation}
Each \(\Xi_j\) lies in \(\cE_{y_j}^{\Omega_*}\).
\end{lemma}

\begin{proof}
The terminal identity is immediate from \(\gamma_0=f\).  If \(j<n\) and \(r=r(j)\), then \(\gamma_{n-j}=\gamma_{r+1}=V_r\gamma_r+B_r\) and \(\gamma_r=\gamma_{n-(j+1)}\).  Linearity of \(g\mapsto\Sigma_g\) and \Cref{prop:intrinsic-cascade} give
\[
  \Xi_j
  =
  \Sigma_{B_r}(y_j)
  +
  \cT_{y_j}^{[r]}\Sigma_{\gamma_r}(y_{j+1})
  =
  \Sigma_{B_r}(y_j)
  +
  \cT_{y_j}^{[r]}\Xi_{j+1}.
\]
Support control follows from \(\supp\gamma_r\subset\Omega_*\).
\end{proof}

For \(n=2\), we have \(\gamma_2=V_1V_0f+V_1B_0+B_1\).  Thus the first backward residual step uses stage \(0\), and the second uses stage \(1\), as in \eqref{eq:horner-recursion}.

\subsection{The normalized recursion}
\label{ss:normalized-horner}

We normalize the entire atlas tuple, including its unsafe chart components, to meet the unit-input bound for transport.  By \Cref{prop:chartwise-readout}, the seed and forcing readouts have sup norms \(\norm f_\infty\) and \(\norm{B_r}_\infty\) on \(\Gamma\).  Recall \(G_r\ge1\) and \(G_r\le C_{\rm at}(1+m_r)\) from \Cref{prop:unit-transport}.  Define the normalization scales in physical-stage order by
\begin{equation}
\label{eq:sigma-recursion}
  \sigma_0:=\max\{1,\norm f_\infty\},
  \qquad
  \sigma_{r+1}:=\norm{B_r}_\infty+G_r\sigma_r.
\end{equation}
Then \(\sigma_{r+1}\ge\sigma_r\ge1\).  This one sequence is fixed by the prescribed data and applies to every horizon.

For a physical input \(t\), start at \(Z_0=(\emb([t]),0)\), apply \(Z_{j+1}=\cM Z_j\), and compute \(Z_n\).  Set \(Z_n'=Z_n\) and replay backward by \(Z_j'=\cP Z_{j+1}'\).  The normalized terminal atlas state is
\begin{equation}
\label{eq:normalized-terminal-state}
  \tilde U_n:=\sigma_0^{-1}\cR_f(\operatorname{pr}_1 Z_n).
\end{equation}
For \(j=n-1,\ldots,0\), with \(r=r(j)=n-1-j\), set
\begin{equation}
\label{eq:normalized-horner-step}
  \tilde U_j
  :=\sigma_{r+1}^{-1}\cR_{B_r}(\operatorname{pr}_1 Z_j')
  +\frac{\sigma_r}{\sigma_{r+1}}
   \mathscr T_r(\operatorname{pr}_1 Z_j',\tilde U_{j+1}).
\end{equation}
Only multiplication by fixed scalars occurs in this formula.

\begin{proposition}[Exactness of the normalized recursion]
\label{prop:normalized-horner-exactness}
Let \(y_0=[t]\).  For every \(j=n,{n-1},\ldots,0\), we have the following.
\begin{enumerate}[label=(\roman*),leftmargin=2em]
  \item \(Z_j'=Z_j\) and \(\operatorname{pr}_1Z_j=\emb(y_j)\);
  \item \(\norm{\tilde U_j}_\infty\le1\);
  \item \(\tilde U_j\) is safe-exact over \(y_j\) with witness \(\sigma_{n-j}^{-1}\Xi_j\).
\end{enumerate}
\end{proposition}

\begin{proof}
Assertion (i) follows from \Cref{cor:backward-playback}.  At \(j=n\), the readout is safe-exact with witness \(\Sigma_f(y_n)=\Xi_n\), and its norm is at most \(\norm f_\infty\le\sigma_0\).  Thus (ii)--(iii) hold at the terminal stage.

Assume they hold at \(j+1\), and put \(r=r(j)\).  The source witness is \(\sigma_r^{-1}\Xi_{j+1}\).  By \Cref{prop:unit-transport}, the transported tuple is safe-exact over \(y_j\) with witness \(\sigma_r^{-1}\cT_{y_j}^{[r]}\Xi_{j+1}\), and has norm at most \(G_r\).  The forcing readout has witness \(\Sigma_{B_r}(y_j)\) and norm at most \(\norm{B_r}_\infty\).  Linearity of safe exactness and \Cref{lem:nonautonomous-horner} give the witness
\[
  \sigma_{r+1}^{-1}
  \bigl(\Sigma_{B_r}(y_j)+\cT_{y_j}^{[r]}\Xi_{j+1}\bigr)
  =\sigma_{n-j}^{-1}\Xi_j.
\]
The same update satisfies
\[
  \norm{\tilde U_j}_\infty
  \le\frac{\norm{B_r}_\infty+G_r\sigma_r}{\sigma_{r+1}}=1
\]
by \eqref{eq:sigma-recursion}.
\end{proof}

Every atlas transport therefore acts on the same unit ball, with gate scales controlled by the current mask.  The normalization argument uses linearity of the intrinsic witness, while the implemented gated map remains CPwL on all atlas tuples.

\subsection{Physical readout}
\label{ss:physical-readout}

The final normalized atlas state represents a scaled section over the input residual, and the physical input specifies which lattice coordinate to evaluate.  We first confine the physical input to a fixed parallelotope containing the support window.  Choose integers \(a_i<b_i\) such that the lattice parallelotope
\begin{equation}
\label{eq:physical-box}
  P:=L\prod_{i=1}^d[a_i,b_i]
\end{equation}
contains \(\Omega_*\) compactly in its interior.  Define the scalar clamp
\[
  \operatorname{clamp}_{[a,b]}(x)
  :=
  a+\ReLU(x-a)-\ReLU(x-b)
\]
and the parallelotope clamp
\begin{equation}
\label{eq:parallelotope-clamp}
  \mathscr C_P(t)
  :=
  L\left(
    \operatorname{clamp}_{[a_i,b_i]}((L^{-1}t)_i)
  \right)_{i=1}^d.
\end{equation}
It is CPwL, equals the identity on \(P\), and maps \(\R^d\setminus P\) into \(\partial P\).

On each safe chart, we distinguish the possible physical lifts by their lattice translations.  For a chart \(\alpha\), define the finite carry set
\begin{equation}
\label{eq:carry-set}
  \mathscr C_{\alpha,P}
  :=
  \left\{
    \kappa\in\Lambda:
    (\ell_\alpha(K_\alpha)+\kappa)\cap P\ne\varnothing
  \right\}
\end{equation}
and, for \(\kappa\in\mathscr C_{\alpha,P}\), the compact carry piece
\[
  D_{\alpha,\kappa}
  :=
  \{t\in P:[t]\in K_\alpha,\ t=\ell_\alpha([t])+\kappa\}.
\]
For fixed \(\alpha\), these pieces are pairwise disjoint and separated, because the safe set stays a positive distance from the chart seam.  Choose CPwL plateaus \(\zeta_{\alpha,\kappa}:\R^d\to[0,1]\), for \(\kappa\in\mathscr C_{\alpha,P}\cap I\), equal to one on \(D_{\alpha,\kappa}\) and zero on \(D_{\alpha,\kappa'}\) for every \(\kappa'\in\mathscr C_{\alpha,P}\setminus\{\kappa\}\).  After any global CPwL extension, compose with the scalar clamp \(s\mapsto\ReLU(s)-\ReLU(s-1)\) to preserve the range \([0,1]\).

For \(u\in(\R^p)^I\) with \(\norm u_\infty\le1\), define
\begin{equation}
\label{eq:local-physical-readout}
  \mathscr E_\alpha(t,u)
  :=
  \sum_{\kappa\in\mathscr C_{\alpha,P}\cap I}
  \Pi_1\bigl(\zeta_{\alpha,\kappa}(t),u_\kappa\bigr),
\end{equation}
where the gate acts componentwise.  Let
\[
  C_{\rm ev}
  :=\max\left\{1,\max_{\alpha\in\cA}|\mathscr C_{\alpha,P}\cap I|\right\},
\]
and set
\begin{equation}
\label{eq:physical-readout-map}
  \mathscr E(z,t,U)
  :=
  \operatorname{Sel}_{C_{\rm ev}}
  \left(
    z,
    (\mathscr E_\alpha(t,u_\alpha))_{\alpha\in\cA}
  \right).
\end{equation}

For \(\Xi\in\cE_{[t]}\), let \(\operatorname{ev}_t(\Xi)\) be the zero-th coordinate of its representative in the physical lift \(t\).  In particular, \(\operatorname{ev}_t(\Sigma_g([t]))=g(t)\).

\begin{lemma}[Exact physical evaluation]
\label{lem:physical-readout}
Let \(t\in P\), let \(U\) satisfy \(\norm U_\infty\le1\), and suppose \(U\) is safe-exact over \([t]\) with witness \(\Xi\in\cE_{[t]}^{\Omega_*}\).  Then we have
\begin{equation}
\label{eq:physical-readout-exact}
  \mathscr E(\emb([t]),t,U)=\operatorname{ev}_t(\Xi).
\end{equation}
\end{lemma}

\begin{proof}
Fix a safe chart \(\alpha\), and let \(\kappa_\alpha(t)=t-\ell_\alpha([t])\) be its unique physical carry.  If \(\kappa_\alpha(t)\in I\), write \([\ell_\alpha([t]),w_\alpha]=\Xi\).  The representative in the physical lift \(t=\ell_\alpha([t])+\kappa_\alpha(t)\) is \(\mathsf S_{\kappa_\alpha(t)}w_\alpha\), whose zero-th coordinate is \((w_\alpha)_{\kappa_\alpha(t)}\).  The plateau identities and \(\norm{u_\alpha}_\infty\le1\) therefore give
\[
  \mathscr E_\alpha(t,u_\alpha)
  =
  (u_\alpha)_{\kappa_\alpha(t)}
  =
  \operatorname{ev}_t(\Xi).
\]
If \(\kappa_\alpha(t)\notin I\), then every gate in \eqref{eq:local-physical-readout} vanishes.  By the definition of \(I\), the physical point \(t=\ell_\alpha([t])+\kappa_\alpha(t)\) then lies outside \(\Omega_*\), so support control gives \(\operatorname{ev}_t(\Xi)=0\).  Thus every safe chart candidate equals the same physical value.  All candidates are bounded by \(C_{\rm ev}\), so \Cref{prop:safe-chart-selector} returns their common value.
\end{proof}

\subsection{The main theorem}
\label{ss:general-main-theorem}

Fix exact realizations of the seed \(f\) and the forcing profiles \(B_r\) of widths \(w_f,w_r\) and depths \(\ell_f,\ell_r\), respectively. The memory and physical readout modules are fixed, and the transport has a stage-independent architecture. The variable part of the architectural bound is the cost of the prescribed seed and forcing networks.

\begin{theorem}
\label{thm:general-main}
Under the assumptions of Section~\ref{ss:invariant-window}, for every \(n\ge1\), the nonautonomous iterate \(\gamma_n\) admits an exact ReLU realization \(N_n:\R^d\to\R^p\).  There is a constant \(C\), depending only on \(\Lambda,A,p,J_*,K_{\rm data}\), such that
\begin{equation}
\label{eq:general-width-depth}
\begin{aligned}
  \operatorname{width}(N_n)
  &\le C\max\{w_f,w_0,\ldots,w_{n-1}\},\\
  \operatorname{depth}(N_n)
  &\le Cn+\ell_f+\sum_{r=0}^{n-1}\ell_r.
\end{aligned}
\end{equation}
Outside copies of the prescribed seed and forcing networks, all weights and biases may be bounded by
\begin{equation}
\label{eq:general-weight-bound}
  C\big(
    1+\norm f_\infty+\max_{0\le r<n}m_r
    +\max_{0\le r<n}\norm{B_r}_\infty
  \big).
\end{equation}
In the copies, signed interfaces may duplicate weights and change their signs.
\end{theorem}

\begin{proof}
Given \(t\in\R^d\), first set \(t':=\mathscr C_P(t)\) and carry \(t'\) unchanged through the network.  Since \(t'\in P\), the initialization \(t'\mapsto\emb([t'])\) is CPwL.  Starting from \(Z_0=(\emb([t']),0)\), apply \(n\) copies of the fixed memory map \(\cM\) to obtain \(Z_n\).

Next compute the terminal normalized state \(\tilde U_n\) from \eqref{eq:normalized-terminal-state}.  For \(j=n-1,\ldots,0\), apply one copy of the fixed inverse-memory map \(\cP\), compute the forcing readout \(\cR_{B_{r(j)}}\), apply the stage transport \(\mathscr T_{r(j)}\), and combine them according to \eqref{eq:normalized-horner-step}.  By \Cref{prop:normalized-horner-exactness}, the resulting state \(\tilde U_0\) is safe-exact over \([t']\) with witness \(\sigma_n^{-1}\Sigma_{\gamma_n}([t'])\) and has norm at most one.

At the end of the backward replay, \(Z_0'=Z_0\), so \(\operatorname{pr}_1Z_0'=\emb([t'])\).  The physical readout therefore returns
\[
  v_n(t)
  :=
  \mathscr E(\operatorname{pr}_1Z_0',t',\tilde U_0)
  =
  \sigma_n^{-1}\gamma_n(t')
\]
for \(t'\in P\).

Restore the factor \(\sigma_n\) through
\begin{equation}
\label{eq:sigma-factorization}
  \sigma_n=\sigma_0\prod_{r=0}^{n-1}\frac{\sigma_{r+1}}{\sigma_r}.
\end{equation}
Since \(\sigma_r\ge1\), each ratio is bounded by \(G_r+\norm{B_r}_\infty\), and the initial factor satisfies \(\sigma_0\le1+\norm f_\infty\).  Convert \(v_n(t)\) to signed channels \((v_n^+,v_n^-)\), apply one positive scalar-scaling ReLU layer for each factor, and subtract the channels in the final affine layer.  The channels are nonnegative, so every scaling layer acts exactly.  This uses width \(2p\) and \(n+1\) scaling layers.  Their weights satisfy \eqref{eq:general-weight-bound}, while the internal normalization coefficients \(\sigma_{r+1}^{-1}\) and \(\sigma_r/\sigma_{r+1}\) lie in \((0,1]\).

If \(t\in P\), then \(t'=t\), so the scaled output is \(\gamma_n(t)\).  If \(t\notin P\), then \(t'\in\partial P\).  Since \(\supp\gamma_n\subset\Omega_*\Subset\operatorname{int}P\), both \(\gamma_n(t)\) and \(\gamma_n(t')\) vanish, so the clamped construction is still exact.

The memory maps, clamp, physical readout, finite-cover selector, and state dimensions have fixed architecture.  By \Cref{prop:chartwise-readout}, the terminal seed readout contributes depth at most \(C+\ell_f\) and width at most \(Cw_f\), and stage \(r\) contributes depth at most \(C+\ell_r\) and width at most \(Cw_r\).  The additional state channels and final scaling chain have fixed width and total depth \(O(n)\). Since all prescribed widths are at least one and \(n\ge1\), the fixed overhead is absorbed in the stated estimates. Separate signed-channel interfaces preserve the coefficient bounds outside the prescribed seed and forcing networks.  This proves \eqref{eq:general-width-depth} and \eqref{eq:general-weight-bound}.
\end{proof}

Uniformly bounded profile complexity gives the fixed-width conclusion directly.

\begin{corollary}[Uniform forcing families]
\label{cor:uniform-forcing}
If \(\sup_r w_r<\infty\) and \(\sup_r\ell_r<\infty\), then there are constants \(C_0,C_1\), independent of \(n\), such that \(\gamma_n\in\Ups_{C_0,C_1n}(\ReLU;d,p)\).
\end{corollary}

\begin{proof}
Apply \eqref{eq:general-width-depth} with the uniform bounds on \(w_r\) and \(\ell_r\).
\end{proof}

For fixed masks and forcing, the local coefficients are bounded as well.

\begin{corollary}[Stationary homogeneous and affine refinement]
\label{cor:stationary-main}
Let
\[
  (Vg)(t)=\sum_{\lambda\in J_*}C_\lambda g(At-\lambda),
  \qquad
  Wg=Vg+B,
\]
with compactly supported CPwL \(f,B\).  Then there are constants \(C_0,C_1,C_2\ge1\), independent of \(n\), such that
\[
  V^nf,\ W^nf\in\Ups_{C_0,C_1n}(\ReLU;d,p).
\]
The realizing networks may be chosen with every weight and bias bounded by \(C_2\), independently of \(n\).
\end{corollary}

\begin{proof}
Take the stage mask constant and take \(B_r\equiv0\) or \(B_r\equiv B\).  Then the transport module and forcing readout are fixed at every stage, while \(m_r\), \(\norm{B_r}_\infty\), and hence the scaling factors in \eqref{eq:sigma-factorization} are uniformly bounded.  Apply \Cref{thm:general-main}.
\end{proof}

A fixed finite-dimensional forcing span supplies another uniform family.

\begin{corollary}[Fixed-span forcing]
\label{cor:fixed-span}
Suppose
\[
  B_r=\sum_{\nu=1}^{N_B}\lambda_{r,\nu}B^{(\nu)}
\]
for fixed compactly supported CPwL templates \(B^{(\nu)}\).  Then the forcing readouts have one fixed architecture, so the iterates \(\gamma_n\) have fixed width and depth \(O(n)\), independently of the numerical values of the coefficients \(\lambda_{r,\nu}\).  If in addition the mask matrices and the coefficients \(\lambda_{r,\nu}\) are uniformly bounded, every weight and bias may be bounded independently of the horizon.
\end{corollary}

\begin{proof}
At the outset, choose \(K_{\rm data}\) to contain the support of \(f\) and every template \(B^{(\nu)}\), and construct \(\Omega_*\) accordingly.  Realize the templates in parallel and take their prescribed linear combination.  This gives a fixed architecture for \(B_r\).  If the coefficients \(\lambda_{r,\nu}\) are uniformly bounded, so are the profile-network coefficients and \(\norm{B_r}_\infty\).  Apply \Cref{thm:general-main}.
\end{proof}

\subsection{A finite family of dilations}
\label{ss:varying-dilation}

The construction also applies when the dilations vary among finitely many choices, provided that they share a support window.

\begin{proposition}[A finite family of dilations]
\label{prop:finite-family}
Let \(\mathscr A\) be a nonempty finite family of expansive lattice endomorphisms, and retain the data and mask assumptions of \Cref{thm:general-main}. Suppose there is a compact polyhedral set \(\Omega_*\) with \(K_{\rm data}\subset\operatorname{int}\Omega_*\) such that
\[
  A^{-1}(\Omega_*+J_*)\subset\Omega_*
  \qquad(A\in\mathscr A).
\]
For any prescribed sequence \(A_r\in\mathscr A\), set
\[
  (V_rg)(t)=\sum_{\lambda\in J_*}C_\lambda^{[r]}g(A_rt-\lambda),
  \qquad W_rg=V_rg+B_r.
\]
The estimates of \Cref{thm:general-main} hold with \(C\) depending only on \(\Lambda,\mathscr A,p,J_*,\Omega_*\).
\end{proposition}

\begin{proof}
The support condition gives a common window for all iterates. The atlas, storage set, physical clamp and readout are unchanged. Construct the controller and branch transport for each \(A\in\mathscr A\), taking the largest fixed architecture and coefficient constants over the family. The minimum of the predecessor separation constants is positive, so a single pair \(a,b\) works in all memory maps, each with its own inverse.

At horizon \(n\) the forward memory pass follows \(y_{j+1}=\rho_{A_{n-1-j}}(y_j)\). Backward replay uses the corresponding inverse maps in reverse order, so the first backward update uses physical stage \(0\). The intrinsic cascade identity at stage \(r\) uses \(\rho_{A_r}\) and the branch transport for \(A_r\). The Horner recursion, normalization with the corresponding stage transport bounds, and final scaling and readout then proceed as before. All fixed module costs are bounded by their maxima over the finite family, giving the stated estimates.
\end{proof}

A common norm satisfying \(\max_{A\in\mathscr A}\norm{A^{-1}}_*<1\) suffices for the support-window construction of \Cref{prop:invariant-window}. Equivalently, the joint spectral radius of the family of inverse matrices is less than one \cite{rotastrang}.

Individual expansiveness alone is insufficient even for a common compact invariant window with nonempty interior. For example, on \(\Z^2\) take
\[
  A_1=\begin{pmatrix}2&4\\0&2\end{pmatrix},
  \qquad A_2=A_1^{\mathsf T}.
\]
Both matrices are expansive, while \(A_2^{-1}A_1^{-1}=(A_1^{-1})^{\mathsf T}A_1^{-1}\) has an eigenvalue greater than one, since \(\norm{A_1^{-1}e_2}_2=\sqrt{5}/2\). Suppose that a common invariant window \(\Omega_*\) with nonempty interior exists, and fix \(\lambda\in J_*\). For \(x,y\in\Omega_*\), both \(A_i^{-1}(x+\lambda)\) and \(A_i^{-1}(y+\lambda)\) belong to \(\Omega_*\) for \(i=1,2\). Hence the bounded set of differences \(\{x-y:x,y\in\Omega_*\}\) is invariant under both inverse dilations and therefore under their product. Since this set contains a neighborhood of zero and the product has an eigenvalue greater than one, we arrive at a contradiction.

\section{Conclusion}
\label{sec:conclusion}

The finite atlas selector and the residual-memory lift give a common construction for homogeneous, affine, and nonautonomous lattice refinement. Although the network coefficients can remain bounded, the tolerance for errors in the terminal memory alone decays as \(a^{n-1}\), even with zero initial memory. The effect of replay errors and normalization on the physical readout in finite precision remains open. A further question is how far the construction extends to dilation sequences without a common invariant support window or to CPwL data without compact support.

\section*{Acknowledgments}
This work was supported by the Natural Sciences and Engineering Research Council of Canada through Discovery Grant RGPIN-2020-04389.

\end{document}